\documentclass[11pt,reqno]{amsart}
\usepackage[letterpaper,margin=1in]{geometry}
\usepackage{amsmath,amssymb,amsthm,mathtools,microtype}
\usepackage{tikz}
\usepackage[hidelinks,bookmarksnumbered]{hyperref}
\hypersetup{pdftitle={Collinear triples, cubic curves, and long lines},
 pdfauthor={Sohail (Neel) Sarkar},
 pdfkeywords={collinear points, cubic curves, ordinary lines, incidence geometry}}
\newtheorem{theorem}{Theorem}[section]
\newtheorem{lemma}[theorem]{Lemma}
\newtheorem{proposition}[theorem]{Proposition}
\newtheorem{corollary}[theorem]{Corollary}
\theoremstyle{definition}

\theoremstyle{remark}

\numberwithin{equation}{section}
\newcommand{\R}{\mathbb R}
\newcommand{\Z}{\mathbb Z}
\newcommand{\doi}[1]{\href{https://doi.org/#1}{\nolinkurl{doi:#1}}}
\newcommand{\preprint}[1]{\href{https://arxiv.org/abs/#1}{arXiv:\nolinkurl{#1}}}
\allowdisplaybreaks[2]
\title[Collinear triples, cubic curves, and long lines]{Collinear triples, cubic curves, and long lines}
\author{Sohail (Neel) Sarkar}
\address{University of Toronto, Toronto, Ontario, Canada}
\email{sohail.sarkar@mail.utoronto.ca}
\date{}
\begin{document}
\begin{abstract}
Let $P$ be a set of $n$ points in the real plane, with at most a fixed
number on any line. We prove that every family of quadratically many
collinear triples on distinct lines contains quadratically many triples
whose vertices lie on one irreducible cubic. This answers Problem~69
in Green's list. Two applications of the theorem show that $P$ has
$o(n^2)$ collinear quadruples, answering Problem~71 and its strengthening
with any prescribed number of collinear points. We also prove a stability
statement: if $P$ determines $T$ ordinary lines, where $T\le\eta n^2$
for a sufficiently small fixed $\eta>0$, then one cubic contains all but
$O(1+T/n)$ points of $P$.
\end{abstract}
\maketitle
\raggedbottom

\section{Introduction}
Consider the cubic $y=x^3$, parametrised by
$p(t)=(t,t^3)$ for $t\in\R$. For distinct real parameters
$t_1,t_2,t_3$, the points $p(t_1),p(t_2),p(t_3)$ are collinear
if and only if $t_1+t_2+t_3=0$. Integer parameters in a symmetric
interval therefore give quadratically many collinear triples and
no four points on a line. Green asks whether quadratically many
collinear triples, together with a fixed bound on the number of
points on a line, force a positive proportion of the points onto
a cubic~\cite[Problem~69]{Green}. We allow the triples to be
prescribed in advance.

Fix $k\ge3$. A \emph{realisation} of a family $F$ of triples
assigns distinct planar points to its vertices, at most $k$ on
a line, so that the triples are collinear on distinct supporting
lines. We call the triples edges; no pair belongs to two edges.
The vertices of a subfamily are the union of its edges. Cubics
are zero sets of real homogeneous forms of degree three in an
affine chart; irreducibility is over $\mathbb C$.

\begin{theorem}\label{target}
For every $d>0$ and integer $k\ge3$ there are $\eta>0$ and $n_0$
with the following property. If $F$ is a realisable family of at least
$dn^2$ edges on $n\ge n_0$ vertices, then there is a subfamily
$F'\subset F$ with at least $\eta n^2$ edges such that, in every
realisation of $F'$, all its vertices lie on one irreducible cubic.
\end{theorem}

The subfamily is chosen from the incidences; its cubic may depend
on the realisation. If only $m$ of $n$ ambient points occur in
$F$, then $3|F|\le\binom m2$. Thus $|F|\ge dn^2$ implies
$m\ge\sqrt{6d}\,n$, and the theorem applies in terms of the
ambient size after changing its constants.

\begin{corollary}[Green's Problem 69]\label{green}
Let $P\subset\R^2$ have $n$ points and at most $k$ on any line.
If at least $\delta n^2$ ordered pairs of distinct points span lines
containing a third point of $P$, where $\delta>0$, then a real cubic
contains at least $c(k,\delta)n$ points of $P$.
\end{corollary}
\begin{proof}
Each line accounts for at most $k(k-1)$ of the ordered pairs.
Choose one triple on each such line. This gives at least
$\delta n^2/[k(k-1)]$ edges. Theorem~\ref{target} puts
$\gg_{k,\delta}n^2$ of them on one cubic. Since $s$ vertices support
at most $\binom{s}{2}/3$ edges, the cubic contains
$\gg_{k,\delta}n$ points. Decreasing the constant handles bounded
$n$, for which a cubic through one point suffices.
\end{proof}

\subsection{Four points on a line}
For a finite planar set $P$, let $L_4(P)$ be the number of lines
containing at least four points of $P$, and let $Q_4(P)$ be the
number of its collinear four-element subsets.

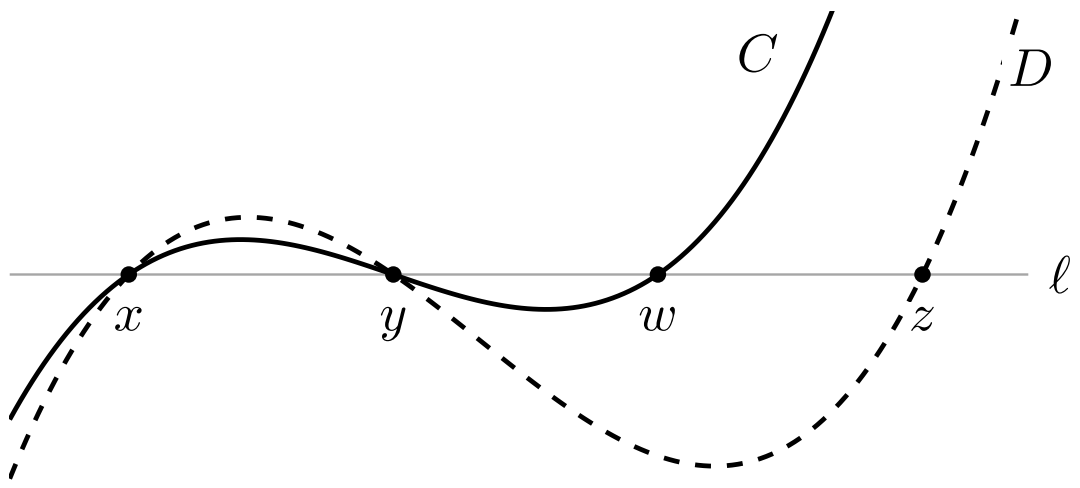
\begin{figure}[htbp]
\centering
\begin{tikzpicture}[x=1.75cm,y=1.20cm,font=\small]
\begin{scope}
\clip (-1.45,-1.15) rectangle (2.40,1.45);
\draw[gray!70,line width=0.45pt] (-1.45,0) -- (2.40,0);
\draw[line width=0.9pt,samples=180,domain=-1.45:2.40]
  plot (\x,{0.5*\x*(\x+1)*(\x-1)});
\draw[dashed,line width=0.9pt,samples=180,domain=-1.45:2.40]
  plot (\x,{0.5*\x*(\x+1)*(\x-2)});
\end{scope}
\foreach \u/\name in {-1/x,0/y,1/w,2/z}{
  \fill (\u,0) circle[radius=1.55pt];
  \node[below=5pt,fill=white,inner sep=1pt] at (\u,0) {$\name$};
}
\node[right] at (2.40,0) {$\ell$};
\node[left,fill=white,inner sep=1pt] at (1.48,1.22) {$C$};
\node[right,fill=white,inner sep=1pt] at (2.30,1.14) {$D$};
\end{tikzpicture}
\caption{Replacing $\{x,y,w\}\subset C$ by $\{x,y,z\}\subset D$,
with $z\notin C$, retains the two common points $x,y$.
They determine the supporting line $\ell$.}
\label{fig:two-cubics}
\end{figure}

\begin{theorem}\label{richlines}
For each fixed integer $k\ge4$,
\[
 L_4(P)=o(n^2),\qquad Q_4(P)=o(n^2),
\]
uniformly over all $n$-point sets $P\subset\R^2$ with at most $k$
points on a line.
\end{theorem}
\begin{proof}
Suppose that $L_4(P)\ge\varepsilon n^2$ for some fixed
$\varepsilon>0$. Choose one triple on each of these lines.
By Theorem~\ref{target}, an irreducible cubic $C$ contains all
three vertices of at least $\eta_1n^2$ selected triples, where
$\eta_1>0$ depends only on $k,\varepsilon$.

Let $\{x,y,w\}$ be one of these triples, and let $\ell$ be its
supporting line. Since $C$ is irreducible, $\ell$ meets $C$ in at
most three distinct points. There is therefore a point
$z\in(\ell\cap P)\setminus C$. Replace the triple by $\{x,y,z\}$;
see Figure~\ref{fig:two-cubics}.
The new triples still have distinct supporting lines. A second
application of Theorem~\ref{target} gives an irreducible cubic $D$
containing at least $\eta_2n^2$ of them, with
$\eta_2=\eta_2(k,\varepsilon)>0$.

Every new triple contains a point outside $C$, so $D\ne C$.
B\'ezout's theorem~\cite[Section~5.3]{Fulton} gives $|C\cap D|\le9$. But each retained line
contains its two distinct points $x,y\in C\cap D$. Consequently
\[
 \eta_2n^2\le\binom{|C\cap D|}{2}\le\binom92=36,
\]
which is impossible for sufficiently large $n$. This proves the
assertion for $L_4$. The inequality $Q_4(P)\le\binom k4L_4(P)$
proves the assertion for quadruples.
\end{proof}

\begin{corollary}[Green's Problem 71]\label{longlines}
For every $c>0$ and integer $r\ge5$, there is $n_0(c,r)$ such that
every $n$-point set in $\R^2$ with $n\ge n_0(c,r)$ and at least
$cn^2$ collinear four-element subsets contains $r$ collinear points.
\end{corollary}
\begin{proof}
Otherwise every line contains at most $r-1$ points, contrary to
Theorem~\ref{richlines}.
\end{proof}

The case $r=5$ is Erd\H{o}s's question recorded as Problem~71
in~\cite{Green}, where the conclusion with $r=100$ is also proposed.
Solymosi and Stojakovi\'c~\cite{SS} constructed, for every large
$n$, sets with no five collinear points and at least
$n^2\exp(-C\sqrt{\log n})$ collinear quadruples. Hence a fixed
power saving cannot replace the little-oh estimate.

\subsection{Few ordinary lines}
A line containing exactly two points of $P$ is called
\emph{ordinary}. If $T$ denotes their number, then the number
of ordered pairs in Corollary~\ref{green} is $n(n-1)-2T$.
Near this largest possible density we obtain a stronger conclusion.

\begin{theorem}\label{stability}
For each fixed integer $k\ge3$ there are constants $\eta_k,C_k>0$
such that the following holds for all sufficiently large $n$.
If $P\subset\R^2$ has $n$ points, at most $k$ on a line, and
$T\le\eta_kn^2$ ordinary lines, then an irreducible cubic contains
at least
\[
 n-C_k(1+T/n)
\]
points of $P$.
\end{theorem}

Thus $T=o(n^2)$ puts all but $o(n)$ points on one cubic.
The proof uses Green and Tao's angular partitions~\cite{GT}
and Section~\ref{sec:arc}, independently of the stationary limit.

\subsection{Earlier work and the proof}
Green and Tao~\cite{GT} describe sets with $O(n)$ ordinary lines;
their results imply Green's cubic conclusion at densities
$1-O(1/n)$. Elekes and Szab\'o~\cite{ES} studied the relation
between collinear triples and cubic curves when the points lie
on algebraic curves of bounded degree. Theorem~\ref{target} imposes no such
algebraic assumption on the point set.

Triangular grids force their vertices onto cubics, and sufficiently
overlapping grids join to give larger subsets on the same cubic.
We seek one such subset carrying quadratically many prescribed
triples. A crossing-number estimate controls these subsets in
small regions. Sections~\ref{sec:add}--\ref{sec:units} produce grids
from additive labels, collapsing strips, or collinearity coefficients
which are units outside a fixed finite set of primes.

If the theorem fails, a projection sweep gives a stationary local
limit. Adjoining bounded coordinates which preserve collinearities
makes large finite restrictions projectively rigid. This yields a
common number field and a fixed finite set of primes, to which the
finite argument applies, contradicting the local estimate.
Related sweep and rigidity arguments appear in the author's
companion paper on visibility~\cite{BL}; the ingredients needed
here are proved in full.

We write $A\ll_{\lambda} B$ if $A\le C_{\lambda}B$ for a constant
depending only on the displayed parameters; $A\asymp_{\lambda}B$
means that both inequalities hold. Unless stated otherwise, $k$
is fixed, and constants may depend on it. All limiting statements
involving the size of a finite configuration keep the other
displayed parameters fixed.

\section{Triangular grids}\label{sec:grids}
We use the triangular grid argument of Green and Tao~\cite[Section~4]{GT}
in its dual form. Put $h=\max(k,5)$. A grid consists of three
disjoint lists of distinct vertices $P_i,Q_j,R_l$, indexed by
$[-h,h]\cap\Z$, such that
\begin{equation}\label{tabledef}
 \{P_i,Q_j,R_l\}\in F\qquad\text{whenever}\qquad i+j+l=0.
\end{equation}

\begin{lemma}\label{table}
In every realisation the vertices of a grid lie on a unique
irreducible cubic.
\end{lemma}
\begin{proof}
For $a+b+c=0$ and $|a|,|b|,|c|<h$, each row and each column of
\[
 \begin{array}{ccc}
 P_{a-1}&Q_b&R_{c+1}\\
 R_c&P_{a+1}&Q_{b-1}\\
 Q_{b+1}&R_{c-1}&P_a
 \end{array}
\]
is an edge. The six lines are distinct, and their row--column
intersections are the nine entries. By Chasles's theorem
\cite[Proposition~4.1]{GT}, a cubic through eight contains the ninth.

Choose a cubic through eight entries at $(0,0,0)$ and $P_2$, possible
since cubic forms have dimension ten. Shifts $(1,-1,0),(1,0,-1)$
supply $Q_{-2},R_{-2}$. Then $(0,1,-1),(0,-1,1),(-1,1,0)$ supply
$Q_2,R_2,P_{-2}$. For $s\ge3$ use $(s-1,-1,2-s)$ to obtain $P_s$,
and permute and negate to complete the induction.

A real cubic reducible over $\mathbb C$ has a real linear factor
by conjugation and odd degree. Three lines cover at most
$3k<6h+3$ vertices, since two real points determine a real line.
For a line and an irreducible conic, every edge must meet the
line in a vertex. Each vertex
occurs in at most $2h+1$ edges, whereas the grid has
$\sum_{i=-h}^h(2h+1-|i|)=3h^2+3h+1>k(2h+1)$ edges. This proves
irreducibility, and B\'ezout gives uniqueness.
\end{proof}

Two irreducible cubics sharing ten points coincide. Let
$\mathcal C(F)$ consist of the maximal sets obtained from the
vertex sets of grids by repeated application of the rule
\[
 D_1,D_2\longmapsto D_1\cup D_2\quad\text{if}\quad
 |D_1\cap D_2|\ge10.
\]
Write $F[D]$ for the edges contained in $D$ and put
$b(F)=\max_{D\in\mathcal C(F)}|F[D]|$, with empty maximum zero.
Distinct members of
$\mathcal C(F)$ meet in at most nine vertices. If $E\subset F$,
each member of $\mathcal C(E)$ lies in one of $\mathcal C(F)$,
so $b(E)\le b(F)$.

To prove Theorem~\ref{target}, it is enough to show that
$b(F)\gg_{d,k}n^2$. Indeed, all the grids
used to obtain $D$ are still present in $F[D]$. Lemma~\ref{table}
and B\'ezout therefore apply to every realisation of $F[D]$ itself.

\section{Short arcs of cubics}\label{sec:arc}

Let $P$ be a set of $n$ points with distinct abscissas, and let
$\mathcal D$ be a collection of subsets of $P$ such that
\[
 |D\cap D'|\le9\qquad(D\ne D').
\]
Suppose each $D$ lies on an irreducible cubic $C_D$. Different members of $\mathcal D$ may lie on the same cubic.

Decompose each cubic $f(x,y)=0$ into smooth graphs by cutting at
zeros of the leading coefficient in $y$ and at abscissas where
$f=f_y=0$. B\'ezout's theorem bounds the number of cuts, and each
excluded vertical line contains at most three curve points. Thus
there are boundedly many graphs and exceptional points.

For positive integers $a,L$, call $p\in D$ a \emph{start} if a
closed arc of one of these graphs runs rightwards from $p$ to a
point $q\in D$, contains at least $a$ points of $D$ in its
interior, and lies in a window
\begin{equation}\label{arc-window}
 x_p\le x\le x_q,\qquad f_-(x)\le y\le f_+(x)
\end{equation}
containing at most $L$ points of $P$. Here $f_-,f_+$ are affine;
one of $p,q$ lies on the lower boundary and the other on the upper
boundary. The window and the witnessing arc may depend on $p$ and $D$.

\begin{lemma}\label{arc-count}
If $a^2/L$ is sufficiently large, then the number of members of
$\mathcal D$ with at least $s\ge1$ starts is
\[
 \ll_{a,L}\frac ns+\frac{n^2}{s^3}.
\]
More generally, assign a nonnegative weight $r_D$ to each $D$,
not exceeding its number of starts. For $1\le W\le H$,
\begin{equation}\label{arc-dyadic}
 \sum_{W\le r_D\le H}r_D^2
 \ll_{a,L}nH+\frac{n^2}{W}.
\end{equation}
\end{lemma}
\begin{proof}
Any set of at most $4L$ points contains $a$ vertices from each
of at most $O(L/a)$ members of $\mathcal D$. Otherwise, with
$j=\lfloor8L/a\rfloor+1$, the union of $j$ such intersections
would contain at least
\[
 ja-9\binom j2>4L
\]
points, provided $a^2/L$ is sufficiently large. We may assume
$a\le L$, since otherwise there are no witnessing arcs.

Fix endpoints $p,q$. The union of all their witness windows
contains at most $4L$ points of $P$. Every window contains the
chord $pq$. Above this chord, the regions bounded by an upper
line through $p$ are nested as its slope varies, and each contains
at most $L$ points. Their union therefore does too, by finiteness
of $P$. The other upper family, through $q$, and the two lower
families have the same property. Each member $D$ using the pair
contributes at least $a$ points to this union. Thus the pair is
used by only $O(L/a)$ members.

Now take $t$ members of $\mathcal D$ with at least $s$ starts
each, and choose one witnessing arc per start. On each graph of
each distinct cubic, consider all these arcs together. Repeatedly
choose the arc with earliest right endpoint and delete all arcs
meeting it. Every arc deleted at a step contains that right
endpoint. Since it contains at most $L$ points of $P$, its
points lie among the $L$ nearest graph points on either side of
the endpoint, together with the endpoint itself. Hence the arcs
deleted at this step use a common set of at most $2L+1$ points.
The preceding intersection count shows that they come from only
$O(L/a)$ members $D$, each with at most $2L+1$ possible starts.
Thus each step deletes only $O_{a,L}(1)$ arcs.

Draw the surviving arcs as edges, and discard duplicate endpoint
pairs. We obtain a simple graph with at most $n$ vertices and
$e\gg_{a,L}ts$ edges. The crossing number is $O(t^2)$: arcs on the same cubic are
disjoint, and distinct cubics meet at most nine times. Redrawing
in small discs around contacts, including endpoints on other arcs,
costs a bounded number of crossings per pair of arcs. Omit isolated
vertices.

We use $\operatorname{cr}(G)\ge e^3/(64n^2)$ for $e\ge4n$.
Sz\'ekely~\cite[Theorem~1]{Szekely} states the constant $1/100$;
the short argument below gives $1/64$. In a minimum-crossing drawing, adjacent edges do
not cross, by exchanging initial arcs and removing loops. Retain each
vertex independently with probability $p=4n/e$. Delete one edge
at each surviving crossing. Euler's planar bound then gives
\[
 p^2e-p^4\operatorname{cr}(G)\le3pn,
\]
which is the stated estimate. Therefore either $e<4n$ and
$t\ll_{a,L}n/s$, or
\[
 \frac{(ts)^3}{n^2}\ll_{a,L}t^2,
\]
giving $t\ll_{a,L}n^2/s^3$. This proves the first assertion.

For~\eqref{arc-dyadic}, group the weights into ranges $[u,2u)$
with $u=W,2W,4W,\ldots$. Each term contributes at most $4u^2$
and comes from a set with at least $u$ starts. The first assertion
therefore sums to $O_{a,L}(nH+n^2/W)$.
\end{proof}

The next observation produces starts in a strip or in a pencil
of lines.
\begin{lemma}\label{arc-produce}
On an open interval $I$, let
\[
 h(x,y)=\frac{y-f(x)}{g(x)},
\]
where $f,g$ are affine and $g$ does not vanish on $I$. For an
interval $J$, put
$S=\{p\in P:x_p\in I, h(p)\in J\}$.
For each $D\in\mathcal D$, all but at most
\[
 O(a+1)+\frac{3|S|(a+2)}L
\]
points of $D\cap S$ are starts, with an absolute implied constant.
\end{lemma}
\begin{proof}
Write the equation of $C_D$ as $F(x,y)=0$. Split its graphs at
the ends of $I$, at the finite boundary levels of $J$, and at
the zeros of $h_xF_y-h_yF_x$. After clearing denominators, the
last expression is a polynomial of bounded degree. It cannot
vanish on a whole graph, for then $h$ would be constant there
and the cubic would contain part of a line. B\'ezout's theorem
therefore bounds the number of further cuts. We lose $O(1)$
points and obtain a bounded number of graphs on which $h$ is
strictly monotone.

List the points of $D\cap S$ on each graph in increasing
abscissa order. Join each point $p$ to the point $q$ that is
$a+1$ places later, when present. The open arc contains the $a$
intervening points of $D$. Since $h$ is monotone and $g$ has one
sign on $I$, the arc lies between the two level lines of $h(p)$
and $h(q)$. On $[x_p,x_q]$ these lines give a window of the
form~\eqref{arc-window}, and every point of $P$ in it belongs
to $S$.

On one graph, an abscissa belongs to at most $a+2$ of these
windows. At a fixed abscissa there are at most three graphs.
Hence the sum of their point counts is at most $3|S|(a+2)$.
At most $3|S|(a+2)/L$ windows fail the size condition. A further
$O(a+1)$ starts are lost at the cuts and at the ends of the lists.
This proves the lemma.
\end{proof}

Apply these estimates to $\mathcal D=\mathcal C(F)$ and put
$H^2=b(F)$. If the required bound fails, realisations with distinct
abscissas give a sequence with
\begin{equation}\label{failure}
 n\to\infty,\qquad |F|\gg n^2,\qquad H=o(n).
\end{equation}
These conditions persist under changes of projective chart and
restrictions retaining $\gg n^2$ edges. Constants may depend on $k$.

\begin{lemma}\label{local}
Suppose $m$ disjoint families each consist of at least $\beta R^2$
edges in $F[D]$, with all their vertices in a region containing
at most $BR$ points of $P$. Both $D\in\mathcal C(F)$ and the
region may vary. Each region is the closed strip between two
piecewise affine graphs of positive separation, with at most $B$
pieces on an interval of abscissas. Then, for $R$ sufficiently large,
\[
 \frac{mR^2}{n^2}\ll_{\beta,B}\frac Hn+\frac1R.
\]
\end{lemma}
\begin{proof}
Consider one family and its region. On a piece bounded by $f$
and $f+g$, use Lemma~\ref{arc-produce} with $h=(y-f)/g$ and
$J=[0,1]$. The cuts at the ends of the pieces cost only $O_B(1)$
points. Thus at most
\[
 O_B\bigl(a+1+R(a+2)/L\bigr)
\]
vertices of $D$ in the region fail to be starts. Each such vertex
belongs to $O_B(R)$ of the selected edges, by pair uniqueness.
Choose $L/a$ sufficiently large in terms of $\beta,B$, then $a$
large enough that $a^2/L$ satisfies Lemma~\ref{arc-count}, and
finally $R$ large enough. With these choices, at least half the
edges of every family have all three vertices at starts.

For each $D$, let $r_D^2$ be the number of surviving edges
assigned to it. The families are disjoint, so $r_D\le H$.
Whenever $r_D>0$, at least one family contributes, giving
$r_D\ge\sqrt{\beta/2}\,R$. Pair uniqueness also shows that
there are at least $r_D$ distinct starts in $D$. We may therefore
apply~\eqref{arc-dyadic} to these weights, obtaining
\[
 mR^2\ll_\beta\sum_D r_D^2
 \ll_{\beta,B}nH+\frac{n^2}{R}.
\]
Division by $n^2$ completes the proof.
\end{proof}

\section{Additive labels}\label{sec:add}
Let $E\subset X\times Y\times Z$ have no repeated pair, with
disjoint parts of size at most $N$. No realisation is required.

\begin{proposition}\label{add}
Suppose $|E|\ge dN^2$ and the vertices have real labels of
multiplicity at most $B$ within each part, summing to zero on
every edge. For sufficiently large $N$ we have $b(E)\gg_{d,B,k}N^2$.
\end{proposition}
\begin{proof}
Choosing one vertex per label independently and uniformly retains
at least $B^{-3}|E|$ edges in expectation. After changing $d$,
assume the labels are injective, with value sets $U,V,W$. A pair
in $U\times V$ is accepted if it comes from an edge; its sum
belongs to $-W$.

Discard vertices of $U$ of degree below $dN/2$ and pad $V$ to
size $N$. A uniform vertex of $V$ has expected neighbourhood size
at least $dN/2$. Call an ordered pair of vertices of $U$ bad
if it has fewer than $\tau N$ common neighbours. The expected number
of bad pairs in the random neighbourhood is at most $\tau N^2$.
Consequently some neighbourhood has size at least $dN/4$ and at most
$4\tau N^2/d$ bad pairs. Put $\epsilon=d^2/256$, and choose $\tau$
sufficiently small in terms of $d$. Deleting vertices with more than
$\epsilon N$ bad partners leaves a set $U'$ of size at least $dN/8$.
Let $V'$ consist of those vertices of $V$ with at least $2\epsilon N$
neighbours in $U'$. There are still $\gg_d N^2$ accepted pairs
between $U'$ and $V'$.

For every $(u,v)\in U'\times V'$, at least $\epsilon N$ neighbours
$u_1$ of $v$ form a good pair with $u$. Each gives at least $\tau N$
choices of $v_1$ in a walk $u,v_1,u_1,v$. These walks give distinct triples
$(u+v_1,u_1+v_1,u_1+v)$ in $(-W)^3$ with alternating sum $u+v$.
Hence each element of $U'+V'$ has at least $\epsilon\tau N^2$
such representations, and $|U'+V'|\ll_d N$.

The union $U'\cup V'$ also has bounded doubling. We recall the
short argument of Petridis~\cite{P}. For finite sets $A,D$, choose
nonempty $T\subset A$ to minimise $K=|T+D|/|T|$. Adding translates
$T+f$ one at a time gives
$|T+D+F|\le K|T+F|$, since an overlap $T_0+f$ saves at least
$|T_0+D|\ge K|T_0|$ on the left. Taking $F=D$ gives
$|D+D|\le K^2|T|$. Applying this with $(A,D)=(U',V')$ and
$(V',U')$ proves the claim.

We next construct an integer model in which equal differences
lift to equal real differences. Put $A=U'\cup V'$ and
$2A=A+A$. The same minimisation, with $D=A$, gives
$|T+2A|\ll_d |T|$. Ruzsa's triangle inequality
\cite[Lemma~3.2]{Tao08} gives
\[
 |2A-2A|\,|T|\le |2A+T|^2,\qquad |2A-2A|\ll_d N,
\]
where the first inequality follows by fixing one representation of
each difference and adding the same element of $T$ to both terms.

Set $M=10|2A-2A|$. There is a real number $\xi$ such that
$\|\xi z\|_{\R/\Z}>2/M$ for every nonzero $z\in 2A-2A$. Indeed
for $\xi$ uniform on a long interval each forbidden event has
probability tending to $4/M$, so the union of the forbidden events
has probability less than one. The map
$a\mapsto\lfloor M\{\xi a\}\rfloor$ is injective on $A$.
Furthermore, equality of two differences of integer labels implies
equality of the original differences: the four rounding errors
would otherwise give $\|\xi z\|_{\R/\Z}<2/M$ for a nonzero
$z\in2A-2A$.

The accepted pairs now occupy positive density in $[0,M)^2$ on
the integer lattice. Partition this square into squares of a fixed
side $m$, discarding the boundary. A positive fraction of the small
squares have density bounded below in terms of $d$. Choose $m$
sufficiently large that the multidimensional
Szemer\'edi theorem~\cite{FK} supplies in each such square an
accepted grid with a common integer step in both directions and
indices $-h\le i,j\le h$. Since there are at most $m$ possible
steps, one occurs in $\gg N^2$ squares. Equal integer differences
lift to equal real differences, so all these grids have the same
nonzero real step $t$. We obtain $\gg N^2$ distinct centres
$(u,v)$ with all pairs $(u+it,v+jt)$ accepted.

The labels $u+it,v+jt,-u-v+lt$ give a triangular grid at each
centre: acceptance supplies the third vertex, and injectivity makes
it unique. Two centres sharing $u$ or $v$ share a whole list of
$2h+1\ge10$ vertices. Hence each connected component of the
bipartite graph of centres lies in one member of $\mathcal C(E)$.
If its components have $e_j$ edges on parts of sizes $a_j,b_j$, then
$\sum_j\sqrt{e_j}\le\sum_j\sqrt{a_jb_j}\le N$. Since
$\sum_j e_j\gg N^2$, the inequality
$\sum_j e_j\le\sqrt{\max_j e_j}\sum_j\sqrt{e_j}$ shows that
one component contains $\gg N^2$ edges. Their central triples are
distinct edges of $E$ in the same member of $\mathcal C(E)$, as required.
\end{proof}

\begin{lemma}\label{maps}
Proposition~\ref{add} holds also for real labels $u,v$ in $X,Z$
and strictly decreasing affine maps $f_q$ in $Y$, each of the three
labellings having multiplicity at most $B$, with $v=f_q(u)$
on every edge.
\end{lemma}
\begin{proof}
As in Proposition~\ref{add}, we may assume the labels are injective.
There are $\gg N$ maps supporting $\gg N$ edges each. Pad the union
of the two real label sets to size $2N$, and apply
\cite[Theorem~2.3]{PRRW} to its Cartesian square. It follows that
$\gg N$ of the corresponding lines are parallel or concurrent.
Parallel lines give additive labels by their common slope and
intercepts, so Proposition~\ref{add} applies.

Suppose instead that the lines concur at $(s,t)$. Discard the one
possible edge at this point and all unused vertices. The relation becomes
$\log|v-t|=\log|f'_q|+\log|u-s|$.
The slopes are distinct and negative, and absolute distances have
multiplicity at most two. Thus Proposition~\ref{add} applies in this
case as well.
\end{proof}

\section{Repeated labels and collapsing strips}\label{sec:height}

When the two outer strips shrink to points in projection, the
middle points act on the outer heights by decreasing affine maps.
We shall now allow the labels of Lemma~\ref{maps} to repeat arbitrarily.
Write $X_u,Z_v$ for the outer fibres and
$Y_{uv}=\{q\in Y:f_q(u)=v\}$.
The restriction to $X_u,Y_{uv},Z_v$ will be called a cell. The cells
partition the edges, although the middle sets can overlap.
Additive labels give cells by taking $f_q(u)=-u-y_q$
for middle label $y_q$.

\begin{lemma}\label{gap}
Let $p_u,r_v$ be probability masses on two finite subsets of $\R$.
Choose $f$ at random from a finite family of strictly decreasing
maps $\R\to\R$, with any distribution, and put
$t_{uv}=\Pr(f(u)=v)$. Then
\[
 A=\sum_{u,v}(p_u r_v t_{uv})^{2/3}\le1.
\]
For each $\eta>0$ there is $\gamma>0$ such that $A\le1-\gamma$
unless some $u,v$ satisfy $\min(p_u,r_v,t_{uv})\ge1-\eta$.
\end{lemma}
\begin{proof}
The row and column sums of $t$ are at most one. Thus the arrays
$P_{uv}=p_ur_v$, $Q_{uv}=p_ut_{uv}$ and $R_{uv}=r_vt_{uv}$
have total masses at most one. The arithmetic-geometric mean
inequality, summed over their entries, gives $A\le1$.
To prove the stability assertion, consider a sequence with $A\to1$.
The arrays then approach one another in $\ell^1$, by Cauchy--Schwarz and
\[
 (\sqrt P-\sqrt Q)^2\le P+Q+R-3(PQR)^{1/3}
\]
and its permutations.

Injectivity gives
\[
 \mathbb E\|f_*p-r\|_1=2-2\sum_{u,v}\min(Q_{uv},R_{uv})=o(1)
\]
where $f_*p$ is the image law. For a lower ray $I$ and an upper
ray $J$, the sets $I,f^{-1}J$ are nested. Uniformly in the rays,
\[
 p(I)r(J)=\mathbb E\min\{p(I),(f_*p)(J)\}+o(1)
         =\min\{p(I),r(J)\}+o(1).
\]
Here the total mass missed by $Q$ is $o(1)$. If neither law has an
atom of mass greater than $1-\eta$, both have rays with mass in
$[\eta/2,1-\eta/2]$. For fixed small $\eta>0$ this contradicts the
displayed identity. The image-law estimate makes the largest masses differ by $o(1)$,
so both tend to one. At their pair, $\|P-Q\|_1\to0$ gives
$t_{uv}\to1$, proving the gap.
\end{proof}

For positive part sizes $a,b,c$ write
$M=\max(a,b,c)$, $W=(abc)^{2/3}$ and $D_E=|E|/W$.
By pair uniqueness $D_E\le1$ and
\begin{equation}\label{ratio}
 \min(a,b,c)\ge D_E^3 M,
\end{equation}
since for $a\le b\le c$ we have $D_E^3\le ab/c^2\le a/c$.
Taking $p_u,r_v$ to be relative fibre sizes and $f=f_q$ for
uniform $q\in Y$ gives $t_{uv}=|Y_{uv}|/b$. The sum of the
cell weights is therefore $AW$.

\begin{lemma}\label{cells}
Fix $\delta,\beta>0$ and $M_0\ge1$.
Suppose the part sizes are at most $N$ and a family of cells
contains at least $\delta N^2$ edges in total. In each such cell
of maximum part size $M'\ge M_0$ suppose the restricted edge
family $E'$ satisfies $b(E')\ge\beta(M')^2$. Then
$b(E)\gg_{\delta,\beta,M_0,k}N^2$ for sufficiently large $N$.
\end{lemma}
\begin{proof}
We may increase $M_0$ in terms of $\beta$. If cells with $M'<M_0$
account for at least half the stated edges, Lemma~\ref{maps} applies
to their union.
Each label has multiplicity at most $M_0$ on the participating
vertices, since $Y_{uv}$ includes every copy of each of its maps.

Otherwise, in each large cell choose at least $\beta(M')^2$ edges
and assign them to a set $D\in\mathcal C(E)$ containing them;
such a set exists by monotonicity.
This assigns at least $\beta\delta N^2/2$ distinct edges. Each
such $D$ contains at least $\beta M'$ points of both outer fibres
by pair uniqueness. Hence each participating outer fibre of size
$s$ occurs for at most $2/\beta$ different sets $D$. Indeed,
$j=\lfloor2/\beta\rfloor+1$ would cover at least
$j\beta s-9\binom j2>s$ points for $s\ge\beta M_0$.

If $e_D$ edges go to $D$ and $u_D,v_D$ count the vertices in
the unions of the corresponding outer fibres on each side, then
$\sum_D\sqrt{e_D}\le\sum_D\sqrt{u_Dv_D}\le 2N/\beta$.
Since the total number of assigned edges is $\gg_{\beta,\delta}N^2$,
some $e_D\gg_{\beta,\delta}N^2$, as required.
\end{proof}

In particular, for additive labels and $|E|\ge dN^2$, cells of
density at least $d/2$ contain at least $dN^2/2$ edges in total,
since $AW\le N^2$. By~\eqref{ratio} each has $\gg_d(M')^2$ edges.
Thus it suffices to bound $b$ from below in the large dense cells.

\begin{proposition}\label{compact}
Suppose a fixed pattern $E$ admits a sequence of realisations with
\[
 x_j(p)\to0\ (p\in X),\qquad
 x_j(q)\to z_q\in(0,1)\ (q\in Y),\qquad
 x_j(r)\to1\ (r\in Z).
\]
If the parts have size at most $N$ and $|E|\ge dN^2$, then for
sufficiently large $N$ we have $b(E)\gg_{d,k}N^2$.
\end{proposition}
\begin{proof}
Suppose the conclusion fails. Among sequences of such patterns
with $M\to\infty$ and $b(E)=o(M^2)$, let $D$ be the supremum
of the limiting densities $D_E$. A diagonal selection attains it. Moreover, $D\ge d$, since $W\le N^2$ and
$M\ge\sqrt d\,N$ in a counterexample. By the definition of $D$,
for each $\tau>0$ there are $\beta>0$ and $M_0$ such that
$D_E\ge D+\tau$ and $M\ge M_0$ imply $b(E)\ge\beta M^2$ for
all such patterns.

In each pattern choose a restriction maximising
$|E|/(abc)^{1/3}=D_E(abc)^{1/3}$. Since $D_E\le1$, this retains
a positive fraction of $abc$ and cannot lower the density. By
\eqref{ratio} the sizes remain comparable, so the new densities
still tend to $D$. Comparing this maximum with the value after
deleting any one vertex in $X$ shows that its degree is at least
$|E|(1-(1-1/a)^{1/3})\ge |E|/(3M)$, and similarly in $Y,Z$.

Fix one pattern and consider its sequence of realisations. Subtract
from the ordinates the affine function through fixed vertices of
$X,Z$, and divide by the largest absolute residual on $X\cup Z$.
This residual is positive, since $|X|+|Z|>k$. After passing to a
subsequence, the outer ordinates have limits $U_p,V_r$. Each outer
part contains a zero, and some limiting absolute height is one.
Thus at least one outer part splits into more than one fibre.
Interpolation also gives a limit $H_q$ for each middle ordinate, with
\[
 H_q=(1-z_q)U_p+z_q V_r,\qquad
 V_r=f_q(U_p),\qquad f_q(u)=\frac{H_q-(1-z_q)u}{z_q}
\]
on every edge $(p,q,r)$.

We claim that no cell contains a fraction $1-\eta$ of all three
parts, for a sufficiently small fixed $\eta=\eta(D)>0$. Indeed,
some vertex lies outside the cell because an outer part splits.
Every edge through that vertex uses another outside vertex:
membership of any two vertices in a cell forces membership of
the third. Its degree would therefore be at most $2\eta M$,
contrary to the degree bound above.

By Lemma~\ref{gap} the cell weights sum to at most $(1-\gamma)W$.
Choose $\tau>0$ so that $(D+\tau)(1-\gamma)<D$. The cells of
density at least $D+\tau$ then account for $\gg_D M^2$ edges.
By the choice of $D$, Lemma~\ref{cells} applies with the above
$\beta,M_0$, contradicting $b(E)=o(M^2)$.
\end{proof}

\subsection{Middle points approaching the endpoints}
We also need to allow the middle points to approach the ends
of the gap. Consider three abscissa intervals
\begin{equation}\label{slabs}
 [-a,0],\quad [u,v],\quad [1,1+c],\qquad
 0<u\le v<1,\quad a\le\alpha u,\quad c\le\alpha(1-v).
\end{equation}
Any fractional linear change $x\mapsto(Ax+B)/(Cx+D)$ below
is made projectively by dividing the ordinate by $Cx+D$ as well.

The next observation will also be used over number fields.
Put $\rho=1/100$.

\begin{lemma}\label{pivot}
Over a field with an absolute value, suppose three parts of size
at most $N$ support $|E|\ge dN^2$ triples on distinct lines with
$0<|x_p|\le\rho|x_q|$ and $|x_q|\le\rho|x_r|$ on each
$(p,q,r)\in E$. For large $N$ there are real labels $A_p,B_r$
such that
\[
 A_p-\log|x_q|-B_r=O(1)
\]
on $\gg_d N^2$ edges, with an absolute error bound.
\end{lemma}
\begin{proof}
Fix $q$, and index its edges by their distinct slopes $t_i$,
with endpoints $p_i,r_i$. Given three slopes, let $t_i$ be the
common endpoint of the two longest sides. Its distances
to $t_j,t_l$ differ by a factor at most two and both dominate
$|t_j-t_l|$.

Let $y=L(x)$ be the line through $p_j,r_l$, and put $u=x/(x-x_q)$.
The function $T(u)=(L(x)-y_q)/(x-x_q)$ is affine in $u$. At the first
endpoints $|u|\le2\rho$, at the last $|1-u|\le2\rho$. Since
$T(u_{p_j})=t_j$ and $T(u_{r_l})=t_l$, its slope has absolute
value at most $2|t_j-t_l|$. Hence
\[
 |T(u_{p_i})-t_j|,\ |T(u_{r_i})-t_l|\le8\rho|t_j-t_l|.
\]
Writing $H_a=y_a-L(x_a)$, we have
$H_a=(x_a-x_q)(t_i-T(u_a))$ for $a=p_i,r_i$. Consequently
\[
 \frac{|H_{p_i}|}{|x_q|}\asymp |t_i-t_j|
 \asymp |t_i-t_l|\asymp \frac{|H_{r_i}|}{|x_{r_i}|}.
\]
By convexity, summing $\binom{\deg q}{3}$ over $q$ gives
$\gg_d N^4$ choices. Hence some pair $p_j,r_l$ occurs
$\gg_d N^2$ times. Fix this pair, and therefore the line $L$.
The corresponding edges $(p_i,q,r_i)$ are distinct by pair
uniqueness. The labels $A_p=\log|H_p|$ and
$B_r=\log|H_r/x_r|$ on their endpoints now have the required property.
\end{proof}

\begin{proposition}\label{twolimit}
Proposition~\ref{compact} still holds if the realisations
satisfy~\eqref{slabs} with $\alpha\to0$, allowing $u,v$ to vary.
\end{proposition}
\begin{proof}
For each $\alpha>0$, use the projective abscissa
\[
 w=\frac{x+2\alpha u}{1+2\alpha(1-v)-x}.
\]
It is positive on all three strips. Comparing numerators on the
left and denominators on the right gives
$w_p/w_q,w_q/w_r\le2\alpha$. Thus Lemma~\ref{pivot} applies
for all sufficiently small $\alpha$. Since the pattern is finite,
we may pass to a subsequence on which the same $\gg_d N^2$ edges
are retained.

Modulo bounded sequences, the labels $A_p,-\log w_q,-B_r$ sum
to zero on these edges. Their finite-dimensional rational span
embeds in $\R$: send a basis to rationally independent real numbers.
In each cell choose $q_0$ in the middle fibre and use the abscissa
$w/(w+w_{q_0})$. The outer limits are $0,1$. In the middle fibre
$\log(w_q/w_{q_0})$ stays bounded, so along a subsequence all
middle limits lie in $(0,1)$. Proposition~\ref{compact} applies
uniformly in these limits. Lemma~\ref{cells} then gives the result.
\end{proof}

\section{Coefficients of the collinearity equations}\label{sec:units}
Fix a number field $K\subset\R$ and a finite set $S$ of finite
places. An $S$-unit is an element of $K^\times$ with valuation
zero at every finite place outside $S$.

\begin{theorem}\label{units}
Let $F$ have $n$ vertices and at least $dn^2$ edges. Suppose vectors
$v_p$ over $K$ represent distinct projective points, with different
edges determining distinct lines, and satisfy $\sum_{p\in e}a_{e,p}v_p=0$ on each edge
$e$, with all $a_{e,p}$ $S$-units. Then $b(F)\gg_{d,k,K,S}n^2$
for sufficiently large $n$.
\end{theorem}
\begin{proof}
A random tripartition retains a $2/9$ fraction of the edges in
expectation. Fix such a partition and omit unused vertices. A generic linear projection
over $K$ to $K^3$ preserves distinct points and distinct selected
lines. Avoiding finitely many vanishing minors also gives coordinates
$d_p(1,x_p,y_p)$, with $d_p\ne0$ and distinct abscissas. Thus, on
an edge $e=(p,q,r)$,
\begin{equation}\label{diff}
 (a_{e,p}d_p,a_{e,q}d_q,a_{e,r}d_r)
 \sim (x_q-x_r,x_r-x_p,x_p-x_q).
\end{equation}

We first work at one place in $S$ or one archimedean place, using
the ordinary modulus at complex places. Put $\rho=1/100$ as before.
We claim that a positive fraction of the edges, depending only on
their density, admits real zero-sum labels with the following
property. Within each triple of fibres there are numbers $h_p$
such that
\begin{equation}\label{balanced}
 \log|a_{e,p}|-h_p,\quad \log|a_{e,q}|-h_q,\quad
 \log|a_{e,r}|-h_r
\end{equation}
differ by $O(1)$ on each edge, with an absolute bound.

After restricting to at least a third of the edges and permuting
the parts, we may suppose that $D=|x_p-x_q|$ is the shortest side.
If the longest side is at most $\rho^{-2}D$ on at least half of
these edges, zero labels and $h_a=-\log|d_a|$ have the required
property by~\eqref{diff}. We may therefore restrict to the remaining
case, where the longest side exceeds $\rho^{-2}D$.

There is an abscissa $o$ from the second part such that
$|x_p-o|\le D$ on a positive fraction of the edges. To see this,
let $t_p$ be the number of partners of $p$. At least $t_p^2/2$
ordered pairs of partners have the first no farther from $p$ than
the second; use the first as $o$ and the second as $q$. Since
$\sum_p t_p^2\gg n^3$, averaging over $o$ proves the assertion.
Delete the $O(n)$ edges through this point and translate by $-o$.
On at least half the remaining edges, after interchanging the first
two parts if necessary, we have
\[
 |x_p|\le |x_q|,\qquad D/2\le |x_q|\le 2D,\qquad
 |x_r|\ge(\rho^{-2}-2)D.
\]
In particular $|x_q|\le\rho|x_r|$. If $|x_p|\ge\rho|x_q|$ on
at least half these edges, zero labels and $h_a=-\log|d_ax_a|$ suffice.
Indeed multiplying the three absolute differences in~\eqref{diff}
by $|x_p|,|x_q|,|x_r|$ respectively gives quantities comparable
to $|x_qx_r|$.

In the remaining case Lemma~\ref{pivot} applies. Round
$A_p,-\log|x_q|,-B_r$ down. Their sums take only boundedly many
integer values, so retain a most frequent sum and subtract it from
the first label. Within a cell,
$\log|x_q|=t+O(1)$ for some $t$. The distances in~\eqref{diff}
are comparable to $|x_r|,|x_r|,e^t$, respectively. Thus we may
take $h_p=-\log|d_p|$, $h_q=-\log|d_q|$, $h_r=t-\log|d_rx_r|$.

Repeat this construction at each of the finitely many places,
retaining $\gg_{d,K,S}n^2$ edges. Combine the label tuples by a real
linear functional which is injective on their finite set of values.
The labels still sum to zero. By Lemma~\ref{cells}, it suffices
to prove the assertion in each large cell of fixed positive density.
Its three fibres refine the fibres at every place, regardless of the
permutations used above. Hence~\eqref{balanced} holds simultaneously
at all these places.

Let $\Gamma$ be the group of $S$-units, and put
$\Lambda(g)=(\log|g|_v)_v$, with coordinates indexed by these
places. The inverse image of a bounded set is finite. Indeed,
bounded valuations at the finite places allow a common integer to
clear the denominators. The resulting algebraic integers have bounded
conjugates and degree, hence bounded minimal-polynomial coefficients.
Collecting the numbers $h_p$ into vectors $H_p$, we obtain
\[
 \Lambda(a_{e,p}/a_{e,q})=H_p-H_q+O_{K,S}(1)
\]
and the same estimate for the other pairs. Project $H_p$ orthogonally
onto the real span of $\Lambda(\Gamma)$. Choose a basis from this
image and round the coefficients of the projected vector to integers.
The resulting vector is $\Lambda(\gamma_p)$ for some
$\gamma_p\in\Gamma$. Since the basis is fixed, the rounding error
is bounded, and the displayed estimate persists after this replacement.

It follows that the ratios of $a_{e,p}/\gamma_p$ on an edge belong
to a fixed finite set. Retain a positive fraction of edges with a
common ratio triple $(c_X:c_Y:c_Z)$. The vectors $c_X\gamma_p v_p$
in the first part, and their analogues in the other parts, then sum
to zero on every retained edge. Distinct projective points remain distinct after scaling. A generic
real linear functional therefore gives injective zero-sum labels,
and Proposition~\ref{add} gives the bound uniformly in the cell.
\end{proof}

\section{Three separated intervals}\label{sec:limit}
Assume~\eqref{failure}. We first separate the three vertices in projection.
For disjoint intervals $I=[a,b]$ and $J=[c,e]$, with $b<c$, put
\[
 \chi(I,J)=\frac{(b-a)(e-c)}{(c-a)(e-b)}.
\]
This cross ratio increases under enlargement and is invariant under
projective changes finite on both intervals.

\begin{lemma}\label{projective}
Under~\eqref{failure}, the edges cannot all cross three disjoint
intervals whose pairwise cross ratios tend to zero. Equivalently,
for each $d>0$, sufficiently small cross ratios and at least $dn^2$
such edges force $b(F)\gg_{d,k}n^2$, provided $n$ is sufficiently large.
\end{lemma}
\begin{proof}
We first obtain~\eqref{slabs} with $\alpha\to0$. Send one interior
point of each interval to three equally spaced points of the projective
circle, and pass to limiting endpoints. At most one arc has positive
length. Indeed, each occupies at most two thirds of the circle, so a
noncollapsed arc has endpoint determinant bounded away from zero for
unit representatives. Two such arcs would bound their cross ratio
below, since the denominator determinants have absolute value at most one.

Place the pole opposite the possibly noncollapsed arc, making it
the middle interval. Normalise the inner endpoints of the shrinking
intervals to $0,1$, so their widths $a,c$ tend to zero. If $u\to0$,
the fixed interior point keeps $v$ away from zero. Thus
\[
 \chi=\frac{a}{a+u}\frac{v-u}{v}\longrightarrow0
\]
implies $a/u\to0$. The other endpoint is treated identically.
After a permutation and a subsequence, Proposition~\ref{twolimit} applies.

Fix a sufficiently large integer $R$ and dualise
$p$ to $t=y_p-sx_p$ in generic coordinates, retaining the strip
coordinates. Choose a rectangle containing all selected edge
points in its interior. Apply the planar cutting lemma~\cite{CF}
to arbitrarily small general-position perturbations of the dual
lines, with parameter $\lceil Cn/R\rceil$. Taking the absolute
constant $C$ sufficiently large gives $O((n/R)^2)$ triangular
cells, each with at most $R$ perturbed lines meeting its interior.
Clip the cells to the rectangle.

With $n,R$ fixed, pass to a subsequence on which the number of
nonempty cells is fixed and their closures converge. Each limit
has at most seven vertices. The positive-area limit cells still
cover the rectangle: their closed union contains the dense
complement of the finitely many degenerate limits. If an original
line meets a limit cell's interior, interior points on opposite
sides of that line show that its perturbations meet the
approximating interiors. Thus at most $R$ original lines meet
each limit interior.

Assign each selected edge point to one positive-area closed
cell $Q$. An original line meeting only its boundary passes
through a vertex, and at most $k$ original dual lines pass
through each vertex. Hence at most $R+7k$ original lines meet $Q$.
The corresponding
primal points lie between
\[
 \min_{(s,t)\in Q}(sx+t)
 \quad\hbox{and}\quad
 \max_{(s,t)\in Q}(sx+t).
\]
Hence they form a region to which Lemma~\ref{local} applies.

Each polygon receives $O(R^2)$ edges, so $\gg n^2/R^2$ polygons
receive $\gg R^2$ each. For fixed $R$ there are finitely many incidence
patterns. Any occurring for arbitrarily large $n$ admits realisations
satisfying Proposition~\ref{twolimit} in the strip coordinates, and
therefore has $\gg R^2$ edges in one member of $\mathcal C(F)$.
By monotonicity, this holds for all these polygons once $n$ is large,
with constants independent of $R$. Letting first $n$ and then $R$
tend to infinity contradicts Lemma~\ref{local}.
\end{proof}

\begin{lemma}\label{rank}
After passing to a subsequence, restricting the configurations, and
changing projective charts, we may put every selected triple across
three fixed separated compact abscissa intervals in $[0,1]$.
\end{lemma}
\begin{proof}
Let $Q_n(s)$ be the $\lceil ns\rceil$th abscissa, for $0<s<1$.
Give each edge of ranks $i<j<l$ mass $n^{-2}$ at $(i/n,j/n,l/n)$,
and take a weak limit $\tau$ on $[0,1]^3$. By~\eqref{failure},
$\tau\ne0$. Pair uniqueness makes every pair marginal dominated
by Lebesgue measure. Pass to limits in $[0,\infty]$ for all ratios
of positive differences of $Q_n$ at rational arguments.

At almost every support triple, some pair $p<q$ has positive limiting
cross ratio in every two disjoint rational interval neighbourhoods.
Here we take the abscissa hulls of the endpoints of those neighbourhoods.
Otherwise, each pair would admit rational neighbourhoods with
limiting cross ratio zero. Shrink the three neighbourhoods so that
all three conditions hold at once. The resulting fixed box has
positive $\tau$-mass, contrary to Lemma~\ref{projective}.

Fix a rational separator $p<t<q$ and put $D_n(s)=|Q_n(s)-Q_n(t)|$.
Two rational $s\ne t$ have the same scale when their distances have
finite positive limiting ratio. Order the scales by asymptotic size,
embed this countable order in $(0,1)$, and extend monotonically on
either side of $t$. Discard the countably many discontinuities.

For rational $a<p<c<t<b<q<e$, a positive limiting cross ratio for
$[a,c]$ and $[b,e]$ makes each width at least a constant times the
gap. In particular,
\[
 D_n(a)\gg D_n(b),\qquad D_n(e)\gg D_n(c).
\]
Shrinking the neighbourhoods shows that $p,q$ have the same scale.
Under product Lebesgue measure, two scales agree with positive
probability only at common atoms; pair domination gives the same
conclusion here. Each atom occupies an interval on either side of
$t$, by monotonicity. Discarding endpoints leaves rational
neighbourhoods of $p,q$ with all four endpoint distances comparable.

Normalise the outside endpoints to $0,1$ and extend the rational
limits monotonically to the extended real line. For all countably
many normalisations, discard discontinuities and endpoints of
constant intervals. The limits at $p,q$ are finite and distinct;
neither lies in a constant interval, which would force the cross
ratio to zero on shrinking. Thus the third rank has a different
limit, possibly infinite. In a chart finite at all three, continuity
gives fixed rational rank neighbourhoods in separated compact
intervals for all large $n$. Their box has positive mass. Restrict
to them, apply the chart, and rescale affinely.
\end{proof}

\section{The stationary limit}\label{sec:sta}

Slopes and intercepts may have different scales. Instead, locate a
line by the number of points below it and the sum of their abscissas;
we shall recover its coefficients from these two quantities.

Fix compact intervals $I_1<I_2<I_3$ in $[0,1]$ with gaps at least
$\delta>0$. We construct a stationary ergodic process in $\R^2$
with countably many labels of abscissas $x_i$ in these intervals.
Every unequal-abscissa pair has a position $z_{ij}$. Selected triples
use one label per interval, have three coincident positions and no
repeated pair. Pair and triple intensities are finite, the latter
positive. Translations preserve label identifications. We require:

\begin{enumerate}
\renewcommand{\labelenumi}{(\roman{enumi})}
\item Almost surely there are heights $h_i$ making the selected
triples collinear, scales $D_R\to\infty$ with $D_{2R}/D_R\to2$
for dyadic $R\to\infty$, and a fixed invertible matrix $A$. Neither heights nor scales
need be stationary. Put $y_i=h_i/D_R$. For fixed $T$ only
$O_T(R)$ labels satisfy $|y_i|\le T$. Write $y=a_{ij}+b_{ij}x$
for a pair line. Uniformly for $|z_{ij}|\le TR$,
\begin{equation}\label{sta:chart}
 (a_{ij},b_{ij})=A^{-1}z_{ij}/R+o(1).
\end{equation}
Conversely bounded coefficients imply $|z_{ij}|=O(R)$.
\item For fixed $T$ and every nondegenerate rational interval $J$,
all but $o(R)$ labels with $|y_i|\le T$ have $\gg_{T,J}R$
selected triples of slope in $J$ in these coordinates.
Each fixed label satisfies the bound eventually.
\item Each two-abscissa marginal of the selected triple intensity
has no point atoms.
\end{enumerate}

\subsection{Spatial averages}
Write $\lambda=|\det A|$. Stationary markings are taken on
ergodic components. Mark spaces are compact metric spaces.
We use the spatial ergodic theorem~\cite{Lind} on dyadic dilates
of fixed rectangles, which form tempered F{\o}lner sequences.
For point counts, apply the theorem to the count in a unit square.
Slightly smaller and larger rectangles then bound the unsmoothed
counts from below and above.

\begin{lemma}\label{sta:emp}
Under (i), for stationary label marks $m_i$ there is a finite
measure $\mu$ charging all three parts such that almost surely
\begin{equation}\label{sta:empirical}
 R^{-1}\sum_i\delta_{(x_i,m_i,y_i)}
 \longrightarrow\mu(dx,dm)\,dy
\end{equation}
vaguely. Pair intensity on $x<x'$ is
$\lambda^{-1}(x'-x)\mu(dx,dm)\mu(dx',dm')$.
It dominates the corresponding selected pair marginals.
\end{lemma}
\begin{proof}
Let $\rho$ be a vague subsequential limit, available by (i).
Spatial averaging gives pair limit $P\,dz$, with positions divided
by $R$ and counts by $R^2$. All unequal-abscissa pairs are recorded,
so on $x<x'$,
\[
 \rho\otimes\rho=\lambda P\,da\,db
       =\frac{\lambda}{x'-x}P\,dy\,dy',
 \qquad (y,y')=(a+bx,a+bx').
\]
Both directions of~\eqref{sta:chart} justify this substitution on
compact tests away from $x=x'$. Each cross-part product is nonzero
by positive triple intensity. Integrating one factor over unit heights
shows that each part has the form $\mu_j(dx,dm)\,dy$. Their three
positive masses are determined by their pair products, as are all
restrictions in $(x,m)$. This proves uniqueness and the pair formula.
\end{proof}

\subsection{The projection sweep}\label{sec:sweep}
Return to Lemma~\ref{rank}, with $n$ the restricted size. Perturb
the projection to separate abscissas while preserving the interval
gaps. We construct (i)--(iii) with $b$ small on large squares.

\begin{figure}[htbp]
\centering
\begin{tikzpicture}[x=1.55cm,y=1.55cm,line cap=round,line join=round,font=\small]
\begin{scope}
\node at (1,2.15) {$y_i-sx_i$};
\draw[thin] (.2,1)--(1.8,1) node[right=3pt] {$1$};
\draw[thin] (.2,1.4)--(1.8,.6) node[right=3pt] {$2$};
\draw[thin] (.2,1.8)--(1.8,.2) node[right=3pt] {$3$};
\fill (1,1) circle (1.7pt);
\draw[black!45,densely dotted] (1,0)--(1,.97);
\draw[->,thin] (-.1,0)--(2.4,0) node[right] {$s$};
\draw[thin] (1,.04)--(1,-.04) node[below=2pt] {$0$};
\node at (.25,-.58) {$s<0:\;123$};
\node at (1.75,-.58) {$s>0:\;321$};
\node at (1,-1) {$123\longrightarrow213\longrightarrow231\longrightarrow321$};
\end{scope}
\begin{scope}[shift={(4,0)}]
\node at (1.5,2.15) {The three swap tiles};
\fill[black!7] (0,0)--(1,0)--(2,.5)--(1,.5)--cycle;
\fill[black!18] (1,.5)--(2,.5)--(3,1.5)--(2,1.5)--cycle;
\fill[black!3] (0,0)--(1,.5)--(2,1.5)--(1,1)--cycle;
\draw[semithick] (0,0)--(1,0)--(2,.5)--(3,1.5)--(2,1.5)--(1,1)--cycle;
\draw[thin] (0,0)--(1,.5)--(2,.5);
\draw[thin] (1,.5)--(2,1.5);
\node at (1,.23) {$12$};
\node at (2,1) {$13$};
\node at (1,.79) {$23$};
\fill (0,0) circle (1.8pt) node[below left=3pt] {$q=0$};
\draw (0,0)--node[below=4pt] {$e_1$} (1,0);
\draw (1,0)--node[below right=2pt] {$e_2$} (2,.5);
\draw (2,.5)--node[right=4pt] {$e_3$} (3,1.5);
\end{scope}
\end{tikzpicture}
\caption{The projection sweep for $p_1=(0,1)$, $p_2=(1/2,1)$,
and $p_3=(1,1)$, with $e_i=(1,x_i)$. The left panel shows
$1$, $1-s/2$ and $1-s$. Resolving the reversal at $s=0$ in
the displayed order gives one tile for each pair. All three pair
marks are $q=0$, whereas the tile for $13$ is
$e_2+[0,e_1]+[0,e_3]$. A pair mark therefore need not lie in its tile.}
\label{fig:sweep}
\end{figure}
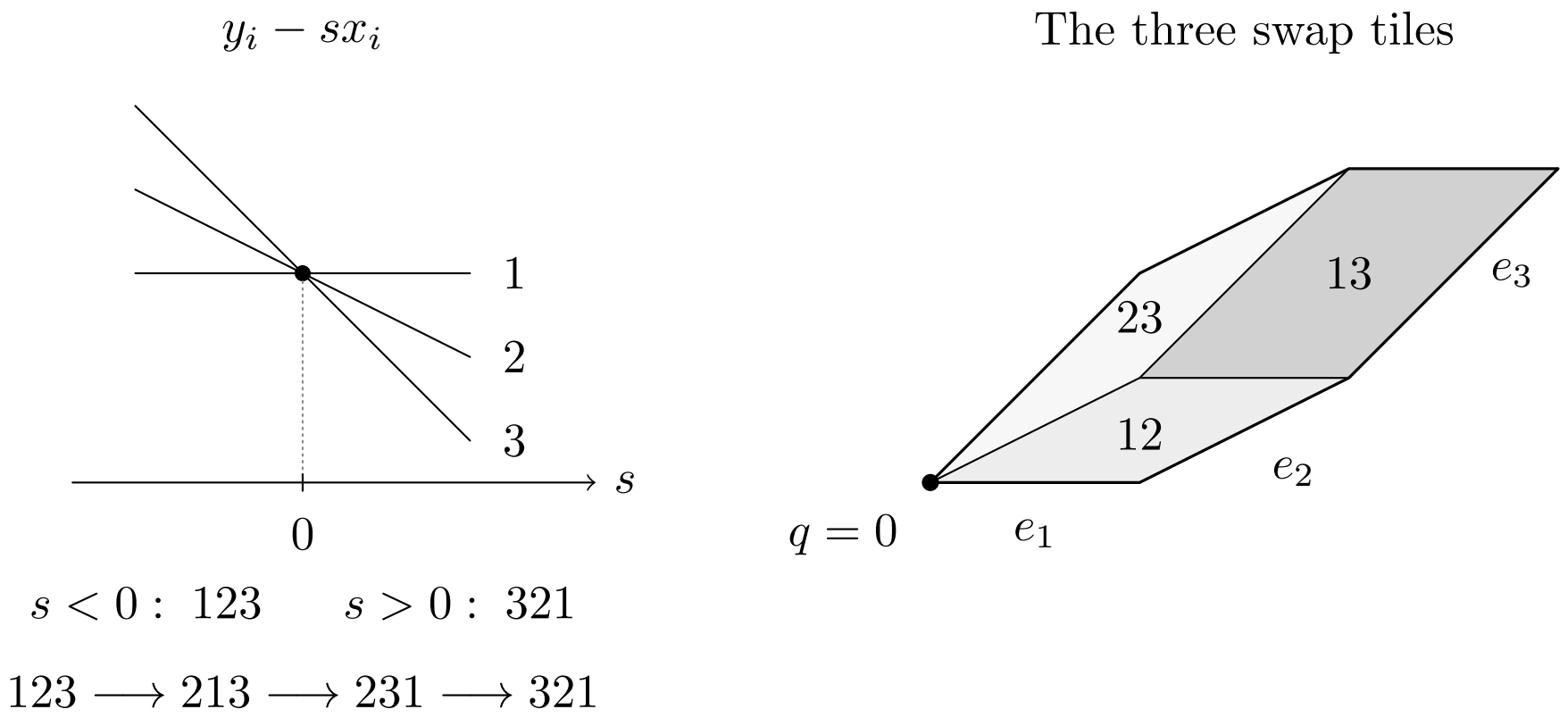

Order the points by increasing $y_i-sx_i$ as $s$ varies, using the
original ordinates. Each collinear block reverses; resolve it into
adjacent swaps crossing each pair once. Draw the path with successive
steps $e_i=(1,x_i)$ in the current order.
Each swap puts the larger abscissa first, adding a parallelogram
of area $x_j-x_i$ for $x_i<x_j$. The paths sweep the polygon
$\sum_i[0,e_i]$ from lower to upper boundary, as in the zonotopal
representation of arrangements~\cite[Section~3.2]{FW}, so these tiles have
disjoint interiors and fill it. Mark the pair at
\[
 q_{ij}=\sum_{p\ {\rm strictly\ below\ the\ pair\ line}}e_p.
\]
The tile is within $O(k)$ of its mark, and an edge's three marks
coincide (Figure~\ref{fig:sweep}).

At each path vertex give the prefix $S$ value $\sum_{i\in S}f(x_i)$
and interpolate affinely on tiles, obtaining $F_f$. The definition is consistent: changing a prefix of fixed size
strictly raises the path at that position. On a tile $x<x'$ the gradient is
\begin{equation}\label{tile}
 \frac{(x'f(x)-xf(x'),\, f(x')-f(x))}{x'-x}.
\end{equation}
Thus $F_f$ is uniformly Lipschitz whenever $f$ is Lipschitz.
At any position we may use the line of a tile there as a cut.
Its strict lower prefix has weighted count within $O(k\|f\|_\infty)$
of $F_f$, by affine interpolation. The same holds for the actual
cut at any pair mark.

At each label $i$ order the cross-part incidences $(i,j)$ by
slope, resolving ties in swap order. Translate a uniform point of
the polygon to zero and subtract $F_f(0)$ in these coordinates.
Keep the functions for rational piecewise linear $f$, including
$1,x$. Retain each pair and edge separately, even at coincident
positions, with the endpoint identifications, abscissas and
induced orders on incidences in each box.

There are $O(n^2)$ pairs and the polygon has area $\asymp n^2$,
so counts in fixed boxes have bounded expectation. Pairs with
$x_j-x_i\ge\epsilon$ have disjoint tile interiors of area at least
$\epsilon$. Thus their local counts are uniformly bounded and only
$O_{k,\epsilon}(n)$ lie within fixed distance of the boundary,
whose length is $O(n)$. All selected triples have separated
abscissas, so positive edge intensity persists in the limit.

To take the limit, give labels and events independent uniform
marks in $[0,1]$ to distinguish them. At bounded counts there are
finitely many discrete patterns and compact continuous data.
The count bounds give tightness, and the functions are
equi-Lipschitz. Extract jointly on an exhaustion by boxes with
null boundaries, keeping identifications across boxes.
The negligible relative boundary area gives stationarity.
By the Skorokhod representation theorem~\cite[Theorem~4.30]{Kallenberg},
couple this subsequence
to its limit for almost sure local convergence, including distance
to the polygon boundary tending to infinity. In each fixed box
with null boundary the discrete data eventually agree and the
continuous marks converge, even when positions coalesce. Retain
the original finite data and
centres by sampling from their conditional laws given these records.

Only now disintegrate the coupling over ergodic components
(see~\cite[Chapter~10]{Kallenberg}), retaining
its unconditioned law for later area estimates. Work on almost every
component of positive edge intensity. Write $P$ for pair intensity in increasing abscissa
order, including ties for now, and $T$ for edge intensity with
the three abscissas marked. A rank square is a square in the
translated $q_{ij}$ coordinates.

\subsection{Recovering the coordinates}
Almost surely, along dyadic $R$,
\[
 F_f(Rz)/R\longrightarrow G_f\cdot z
\]
locally uniformly in the limit process. Indeed, spatial averages of
the bounded stationary gradients converge weakly to their mean.
Equi-Lipschitzness and the value zero at the origin then determine
every uniform subsequential limit.

There is a vector measure $D$ such that
\begin{equation}\label{intensity}
 G_f=\int f\,dD,\qquad
 dP(x,x')=\det(dD(x),dD(x'))\quad(x<x').
\end{equation}
On a tile $x<x'$, the signed area under $(F_f,F_g)$ is
$f(x)g(x')-f(x')g(x)$, by~\eqref{tile}. On a square of side $R$,
interior sides cancel, leaving $\oint F_f\,dF_g$. Counting by marks
costs $O_{f,g,k}(R)$: affected tiles lie in a bounded-width boundary
strip, have disjoint interiors, and the gradients are bounded.
Divide by $R^2$, take the local limit, then let $R\to\infty$.
Uniform convergence and bounded variation on each side justify both
limits by integration by parts. Hence
\[
 \det(G_f,G_g)=
 \int\bigl(f(x)g(x')-f(x')g(x)\bigr)\,dP(x,x').
\]
Taking $g=x,1$ and using $G_1=(1,0)$, $G_x=(0,1)$ represents
both coordinates of $G_f$ by finite measures, defining $D$. Products
of tests determine measures off the diagonal, giving~\eqref{intensity}.

Write $D=g\rho$ for total variation $\rho$, choosing $g$ by dyadic
differentiation. Given the component, sample $(X_1,X_2,X_3)$ from
normalised $T$ independently of the coupling, and fix it. Pair
marginals of $T$ are dominated by $P$, so almost surely
$(X_i,g_i)$, $g_i=g(X_i)$, lies in the support of the graph measure
of $g$ under $\rho$, with
\[
 \det(g_i,g_j)>0\qquad(i<j).
\]
There are therefore $\alpha,\beta>0$ such that
$g_2=\alpha g_1+\beta g_3$. Define $w_{uv}$ by
\[
 \alpha g_1\cdot w_{uv}=u,
 \qquad \beta g_3\cdot w_{uv}=v.
\]
This is an invertible linear change of coordinates.

Use the first incident tile's cut at $Rz$, also allowing the actual
cut at a pair mark. If $g_i\cdot(z'-z)>0$, the cut at $Rz'$ is
strictly above that at $Rz$ somewhere arbitrarily near $X_i$, for
large $R$ and then large $n$. Indeed, each neighbourhood supports
a nonnegative test with $G_f\cdot(z'-z)>0$. The increased weighted
count means that a point there enters the lower prefix. Lipschitz
bounds give the same comparison for positions tending to $z,z'$.

Subtract the same central cut at every scale. Let $P_{uv},Q_{uv}$
be the values of the resulting cut at $X_1,X_3$, multiplied by
$1-\theta,\theta$, respectively, where
\[
 \theta=\frac{X_2-X_1}{X_3-X_1}.
\]
Their sum is its value at $X_2$. By affine interpolation, a comparison
within $\varepsilon$ of $X_i$ costs
$O_\delta(\varepsilon)(|\Delta P|+|\Delta Q|)$. Thus the orders
in $u,v,u+v$ give those in $P,Q,P+Q$ up to vanishing relative
error. We use the following observation.

\begin{lemma}\label{sta:threeorders}
Let $B$ be a closed disc containing $(0,0)$ and $(1,1)$ in its
interior. Suppose $P_j,Q_j$ are bounded functions on $B$, both
zero at the origin and not both identically zero. Assume that,
for every two convergent sequences of positions in $B$, a strict
increase of the limiting $u$-coordinate implies
\[
 \Delta P_j\ge-o(1)(|\Delta P_j|+|\Delta Q_j|).
\]
Assume the analogous assertions for $v,Q_j$ and for
$u+v,P_j+Q_j$. Then
$E_j=\max(|P_j(1,1)|,|Q_j(1,1)|)$ is eventually positive, and
\[
 \sup_{(u,v)\in B}
 \left\|(P_j(u,v),Q_j(u,v))/E_j-(u,v)\right\|_\infty
 \longrightarrow0.
\]
The assertion remains valid if several values are allowed at a
position, provided $(0,0)$ is an allowed value at the origin and
the comparisons hold for every choice of values.
\end{lemma}
\begin{proof}
Divide by $M_j=\sup_B\max(|P_j|,|Q_j|)$. Pass to limits on a
countable dense interior set containing the origin and $(1,1)$.
Include moving positions approaching the supremum and any alleged
failure of the conclusion.

Squeezing between dense positions with smaller and larger $u$
gives a nondecreasing function $p(u)$; the bounds disagree only at
its countably many jumps. The other orders similarly give $q(v)$
and $s(u+v)$. Approximation by the same dense pairs yields
\[
 p(u)+q(v)=s(u+v)
\]
almost everywhere in the interior. Distributional differentiation
by $\partial_u\partial_v$ gives $s''=0$. Overlapping interior
rectangles then make $p,q$ affine with a common nonnegative slope.
Squeezing determines every interior value; the origin fixes both
intercepts at zero.

At the disc boundary, at most one of $u,v,u+v$ is extremal. The
other two have strict interior bounds on both sides and determine
both coordinates, even along moving sequences. The supremum sequence
forces a positive slope, which equals both values at $(1,1)$.
Division by $E_j$ proves the limit. Including an alleged bad sequence
proves uniformity, also for multiple allowed values.
\end{proof}

Use the first incident tile at $(1,1)$ to define
$D_{n,R}=\max(|P_{11}|,|Q_{11}|)$. Comparisons with the central
cut make this positive. For a closed disc $B$ centred at zero
and containing $(1,1)$ in its interior, let $e_{n,R}(B)$ be the
supremum over all allowed cuts in $B$ of
\[
 \left\|(P_{uv},Q_{uv})/D_{n,R}-(u,v)\right\|_\infty.
\]
We claim that
\begin{equation}\label{twoorders}
 \lim_{\substack{R\to\infty\\ R\ {\rm dyadic}}}
 \limsup_{n\to\infty}e_{n,R}(B)=0.
\end{equation}
Otherwise choose dyadic $R_j\to\infty$ with discrepancy bounded
away from zero, then $n_j$ retaining it and approximating the first
$j$ limit functions $F_f$ within $R_j/j$ on the box of radius
$jR_j$. Local convergence at fixed $R_j$ permits this choice.
One fixed rational test in each neighbourhood gives the cut
comparison at convergent positions. Shrinking the neighbourhoods
therefore yields Lemma~\ref{sta:threeorders}, contradicting the
discrepancy and proving~\eqref{twoorders}.

It follows that the subtracted cut at $Rz$, divided by $D_{n,R}$,
is
\[
 a+bx+o(1),\qquad (a,b)=A^{-1}z,
\]
uniformly for $z$ in compact sets and $0\le x\le1$, in precisely
the order of limits in~\eqref{twoorders}. To identify $A$, write
$z=w_{uv}$ and solve
\[
 (1-\theta)(a+bX_1)=u,
 \qquad \theta(a+bX_3)=v.
\]
These equations define an invertible linear map. Comparing the cut
at $2Rw_{11}$ using scales $R$ and $2R$ gives
$D_{n,2R}/D_{n,R}=2+o(1)$.

The cuts at $z=A(\pm(2T+2),0)$ bracket the height strip $[-T,T]$.
Their strict prefixes differ by $O_T(R)$ points, by the first rank
coordinate, so the strip contains $O_T(R)$ labels. A line in the
strip over $[0,1]$ has its prefix nested between these cuts; bounded
path steps put it within $O_T(R)$ of the centre.

Choose a dyadic $R_0$ so that, for every later dyadic scale, the
ratio of successive normalisations lies between $3/2$ and $5/2$
once $n$ is sufficiently large for that scale. Divide the adjusted
heights by $D_{n,R_0}$. A diagonal subsequence gives
\[
 D_{n,R}/D_{n,R_0}\longrightarrow D_R,
 \qquad D_{2R}/D_R\longrightarrow2.
\]
Hence $D_R\to\infty$. Each label belongs to a cut at some fixed
large scale, bounding its adjusted height. Pass to limits $h_i$;
selected collinearities persist.

Discard pairs with equal limiting abscissas. The cut comparisons
and the strip bound, applied with slack to finite lists, give (i).
Every pair of labels with distinct abscissas is still recorded.
Indeed, its line has bounded coefficients at some fixed large scale,
so the corresponding finite pairs stay in a bounded rank box.

\subsection{The local estimate in the limit}\label{sec:forbid}
Write $F_R$ for the edge pattern in the rank square $[-R,R]^2$
before thinning. By local convergence this finite family occurs
in the approximating configurations.

\begin{lemma}\label{rare}
On the union of components of positive edge intensity,
$b(F_R)/R^2\to0$ in probability along dyadic scales.
\end{lemma}
\begin{proof}
For this estimate we use the unconditioned coupling. Each finite
centre is then uniform in its polygon. Suppose that for arbitrarily large $R$
the event $b(F_R)\ge cR^2$ on the indicated components has
probability at least $p>0$, for fixed $c>0$. Bound $\|A\|$ and
$\|A^{-1}\|$ outside a set of probability less than $p/4$.

Use~\eqref{twoorders} before the subsequence extraction of heights.
For all large $R$ and then all large $n$, the family $F_R$ occurs
in the finite square of radius $2R$ about the centre. Its lines
have bounded normalised coefficients, so the bracketing cuts
enclose its vertices in a strip of $O(R)$ points with a uniform
constant. The probability that $R$ is still too small tends to
zero. Thus for each sufficiently large $R$ in the sequence, with
probability at least $p/2$ the finite square eventually contains
$cR^2$ edges of some $F[D]$ in such a strip, by monotonicity of $b$.

Apply Fatou's lemma with $R$ fixed. For all sufficiently large $n$,
at least a proportion $p/3$ of the finite centres has this property. They occupy area
$\gg n^2$. Doubling the radii of a maximal disjoint collection of
their squares covers the centres, so we have $\gg n^2/R^2$
edge-disjoint families. This contradicts Lemma~\ref{local} on
taking $n\to\infty$ and then $R\to\infty$.
\end{proof}

We can now verify (iii). Suppose a pair marginal has an atom. Then,
on that component, $\gg R^2$ edges of $F_R$ have these same
two abscissas by spatial averaging. Their third abscissas belong
to the remaining separated interval. In a fixed projective chart
of the abscissa line send the two atoms to $0,1$ with that interval
strictly between them, placing the pole in the other gap. For
each fixed $R$ the approximating finite sets then give the
sequence of Proposition~\ref{compact} on these edges.
There are $O(R)$ labels by (i). Thus $b(F_R)\gg R^2$ eventually,
with a sample-dependent positive constant. By
Lemma~\ref{rare} this can occur only on a null set.

\subsection{Positive degrees in every slope interval}\label{sec:thin}
To obtain (ii), we delete labels of small selected degree by a
stationary rule. Count each original
cross-part pair once at each endpoint, calling these incidences.
Along each label $i$ the order is still by nondecreasing slope.
Subtracting an affine function and rescaling by a positive factor
preserve this order. Slopes pass to the limit since the abscissas
are separated across parts. For a bounded open interval $J$ and
$|h_i|\le T D_R$
the number of incidences with normalised slope in $J$ is
$\asymp_{T,J}R$, all in a rank box of radius $O_{T,J}(R)$.
The upper bound follows from the bracketing cuts and the fact that
partners are distinct. For the lower bound, apply Lemma~\ref{sta:emp}
to partners in another part; that lemma uses only (i). For each partner abscissa the
allowed height interval has length at least $\delta|J|$.
The lower bound is uniform. Indeed, a sequence violating it would
have a convergent subsequence of $(x_i,h_i/D_R)$, and a smaller
open range of partner heights would work throughout that subsequence. Thus every fixed label's order is
locally finite in slope and unbounded in both directions.
At equal slopes, retain the recorded order of incidences.

At a selected triple $\{i,j,l\}$ the incidences $(i,j)$ and
$(i,l)$ have the same position and first label. We distinguish
the full ordered incidence, including its place in the order at
$i$. Let $I$ be the intensity of all ordered cross-part incidences.
For a bounded test $f$ the Palm law of the rooted configuration is
(see~\cite[Sections~2 and~4]{LT})
\[
 \mathbb E^\circ f
 =\frac1I\,\mathbb E\!
 \sum_{(i,j):\,z_{ij}\in[0,1)^2}
 f(\tau_{z_{ij}}\omega,(i,j)),
\]
where $\tau_z$ moves $z$ to the origin. The successor replaces
$j$ by the next partner of $i$ and recentres at the resulting
incidence, even when the displacement is zero. It is invertible
and preserves the Palm law. Indeed, for $f\ge0$ send the value
of $f$ at each successor along its incoming arrow. Summing over source and
target unit squares, stationarity equates the mean mass sent
and received per square, and each incidence has one predecessor.

At each vertex of a selected edge, mark the incidence with the
partner of smaller abscissa. This choice remains fixed: a mark is
erased precisely when its edge is deleted. Always use the original
successor, even through deleted partners. By Birkhoff's theorem
\cite[Theorem~6.2.1]{Durrett}, the forward and backward frequencies of marks have a common limit
$p_i$, the conditional mean given the successor-invariant field.
This holds at every incidence almost surely, since Palm null
events have zero expected count in every integer unit square.

Delete all labels with $p_i<\epsilon$, together with their edges.
Recompute the frequencies of the remaining marks, always on the
original incidence lists, and repeat. Each lost edge costs at least one mark
on a newly deleted label. Since deletion is invariant along its
list, these marks have intensity at most $\epsilon$ times the
incidence intensity on the newly deleted labels. The deleted sets
are disjoint, so the total loss is at most $\epsilon I$. Choose
$\epsilon$ small enough to leave positive edge intensity. The mark
indicators decrease, so conditional monotone convergence gives
final frequency at least $\epsilon$ on every surviving label.

Call an incidence on a surviving label exceptional if in either
direction some prefix of length $\ge N$ has marked fraction
differing from its final limit by more than $\epsilon/2$.
Its intensity $b_N$ tends to zero. In a box of radius $CR$ the
upper limit of the exceptional count divided by $R^2$ at threshold
$\lfloor\sqrt R\rfloor$ is at most $4C^2 b_N$ for each fixed $N$,
by monotonicity and spatial averaging. Hence the count is $o(R^2)$.
The consecutive list for $J$ has length $\gg R$. From any
nonexceptional incidence count to both ends, losing $O(\sqrt R)$
short terms. This gives $\gg R$ marks, and only $o(R)$ lists
consist entirely of exceptions. For each fixed label use a fixed
incidence. Both ends have offsets $O(R)$ by the bounded-slope count,
so differences of prefix counts have error $o(R)$. This proves (ii).
After these deletions, keep every unequal-abscissa pair and every
surviving selected triple.

\section{Projective rigidity}\label{sec:rigid}
Near a line of slope $b$, the normal velocity $G-bF$ satisfies
the scalar-lift equations. We first identify its limiting law. The
extra marks below may be chosen after observing the whole window,
as finite motions will be.

\begin{lemma}\label{recenter}
Fix the joint stationary ergodic law of the configuration and its
original marks. Write $U_i$ for the original label mark, which
includes $x_i$; finite-valued marks on finite subconfigurations are
also allowed. Almost surely the following assertion holds for every
choice of additional label marks $m_i^R$ in a fixed compact metric
space. These marks may depend on the entire sample and on $R$.

Take a subsequential vague empirical limit and disintegrate it as
\[
 R^{-1}\sum_i\delta_{(U_i,y_i,m_i^R)}
 \longrightarrow\mu(dU)\,dy\,\Lambda_{U,y}(dm).
\]
At each scale, choose the marks before sampling $(a,b)$ uniformly
from a compact rectangle $Q$ of positive area, and then recentre
at $RA(a,b)$. There are joint subsequential local limits with the
sampled parameters. For almost every $(a,b)$, the conditional law
of such a limit is stationary, and its pair intensity on $x<x'$
is
\[
 \lambda^{-1}(x'-x)\nu_{a,b}\otimes\nu_{a,b},\qquad
 \nu_{a,b}(dU,dm)=\mu(dU)\Lambda_{U,a+bx}(dm).
\]
Here the conditioning is on $(a,b)$ alone. The projection onto the
original marked configuration has its original ergodic law, even
if one subsequently conditions on translation-invariant data.

Every label observed in a bounded region after recentring satisfies
$y_i=a+bx_i+o(1)$. One may use an isolated mark to denote omission.
If that mark has zero $\nu_{a,b}$-mass for almost every $(a,b)$,
then no omitted labels occur in the local limit. In particular, one
may omit $o(R)$ labels in every bounded height strip.
\end{lemma}
\begin{proof}
Fix the full-measure event of spatial convergence for a countable
determining family of local tests and rational rectangles. It depends
only on the original process, so every choice of extra marks is
allowed on the same sample.

Spatial averaging, with parameter tests approximated on rational
rectangles, gives the original law independently of $(a,b)$.
Compact extra marks leave the count bounds unchanged. Thus
Section~\ref{sec:sweep} gives local limits preserving label
identifications. A fixed translation changes the sampling region
by relative area $O(1/R)$ and the parameters by $O(1/R)$.
The conditional law is therefore stationary, first for rational
translations and then, by continuity, for all translations.

Further conditioning on invariant data gives stationary projected
laws averaging to the original ergodic law. Extremality makes each
projection equal to that law almost surely. This assertion concerns
the original marks, not independence of the extra marks.
Height witnesses may be restored under such conditioning from
their original conditional law given the marked configuration;
they need not themselves be stationary marks.

For the pair intensity, take a nonnegative compactly supported
continuous position test $\psi$ of integral one, and an endpoint-mark
and parameter test $\phi$ supported inside $Q$ where
$x'-x\ge\varepsilon>0$. Fix the marks, suppress them in the
notation, and extend $\phi$ by zero. Substituting
$z=z_{ij}-RA(a,b)$ gives one pair's contribution as
\[
 \frac{1}{\lambda R^2|Q|}
 \int_{\R^2}\psi(z)\,
 \phi\bigl(A^{-1}(z_{ij}-z)/R\bigr)\,dz.
\]
Replace the argument of $\phi$ by $(a_{ij},b_{ij})$. Both directions
of~\eqref{sta:chart} bound contributing coefficients and give
$|z_{ij}|=O(R)$, hence bounded endpoint heights. Only $O(R^2)$
pairs contribute, so uniform continuity gives total error $o(1)$.

Away from $x=x'$, pair coefficients depend continuously on endpoint
coordinates. Apply the empirical product limit and substitute
\[
 y=a+bx,\qquad y'=a+bx',\qquad
 dy\,dy'=(x'-x)\,da\,db.
\]
This gives the proposed intensity integrated over $(a,b)$, without
assuming continuity of $\Lambda_{U,y}$ in $y$.

Truncating nonnegative local counts before taking limits bounds the
limiting intensity above by this measure. Forgetting the extra marks
gives equality by Lemma~\ref{sta:emp}. Thus the nonnegative difference
has zero projection and vanishes. Let $\varepsilon\downarrow0$
and disintegrate over $(a,b)$ to obtain the conditional formula.

Every label has an incident pair, so zero endpoint intensity excludes
omissions. Finally, $z_{ij}/R=A(a,b)+o(1)$ in a bounded recentred
box; \eqref{sta:chart} gives the height comparison.
\end{proof}

\subsection{Bounded lifts}\label{sec:lifts}
A scalar lift satisfies, on every selected triple $x_i<x_j<x_l$,
\begin{equation}\label{sta:bary}
 u_j=(1-\theta)u_i+\theta u_l,\qquad
 \theta=(x_j-x_i)/(x_l-x_i).
\end{equation}
Let $K$ be the space of bounded lifts.

\begin{lemma}\label{sta:windows}
Fix $0<\eta<\delta/100$. Use windows $|y_i|\le1$ on the outer
parts and $|y_i|\le1-\eta$ on the middle part. After omitting
$o(R)$ labels, retaining every fixed label eventually, each
remaining label has $\gg R$ retained triples in each of two
bounded slope intervals separated by a fixed gap. For outer
$|y_i|\ge1-3\eta$ both partners can be required to have
$|y|\le1-2\eta$. Moreover $\dim K<\infty$.
\end{lemma}
\begin{proof}
For outer $|y_i|\ge1/2$ choose two separated rational intervals
in $(1/8,1/4)$ in absolute slope, with inward sign. Both heights
decrease in magnitude by at least $\delta/8$. Otherwise, including
the middle part, use two separated intervals in $(0,\eta/2)$.
Delete the exceptions in (ii), costing $o(R)$ triples per remaining
label by pair uniqueness.

We use a Gram-matrix rank estimate, as in~\cite[Section~3.2]{DSW}.
Normalise the columns of the retained equations~\eqref{sta:bary}
to unit length. Each had $\gg R$ entries of magnitude at least
$\delta$, and two overlap at most once. With $O(R)$ columns, the
Gram matrix has off-diagonal entries $O(R^{-1})$ and squared
Frobenius distance $O(1)$ from the identity, bounding its nullity.
Independence of finitely many lifts is witnessed on finitely many
labels, eventually retained. Hence $\dim K<\infty$.
\end{proof}

Component indicators belong to $K$, so there are finitely many
components. Choose one uniformly and pass to an ergodic component
of this marking. The original ergodic law is unchanged. The restriction
inherits (i)--(iii) and has positive selected intensity, being
stationary and containing edges.

Put $r=\dim K$ on this system. Complete $1,x$ to a stationary
basis by $r-2$ independent uniform draws from the supremum unit ball
using normalised Lebesgue measure. This intrinsic choice works
almost surely. Indeed in a measurable enumeration the ball is
compact in the product topology. Its finite projections are
measurable as decreasing intersections of projections for finite
systems with coordinates in $[-1,1]$. Their maximal dimension gives $r$, and
the first full-dimensional projection onto $r$ coordinates
provides a measurable chart. A change of chart multiplies volume
by a constant, so its normalisation is independent of this choice.

Pass to an ergodic component with these basis marks
$U_i=(1,x_i,\ldots)$, and let $\mu$ be their measure in
Lemma~\ref{sta:emp}.
Almost surely every label lies in its support, by pair intensity
and incidence. Let $\mu_*$ be the restriction obtained by removing all atoms
of the abscissa marginal. Its support already spans $\R^r$. Indeed, by
(iii) and pair domination every edge has at least two labels in
$\operatorname{supp}\mu_*$, so~\eqref{sta:bary} puts all labels
in its span. The $U_i$ span $\R^r$ by independence of the lifts.
For each fixed degree, polynomial identities in $(U,h)$ on large
retained windows are precisely those on
$\operatorname{supp}\mu\times\R$. In fact the Gram matrices of
monomials in $(U,y)$ with weights $1/R$ converge to those for
$\mu\,dy$ on the windows. A polynomial in the limiting kernel
vanishes for almost every height in an interval, hence for every
height, for $\mu$-almost every $U$. Continuity extends this to
the support. Thus this kernel already lies in each finite kernel.
On a fixed complement the limiting Gram matrix is positive definite,
so the kernels eventually agree. Rescaling the height preserves
this assertion, even for coefficients chosen after seeing the sample.

\subsection{Planar motions}
An infinitesimal motion preserves, to first order, the vanishing
of the three-row minors on selected triples of homogeneous vectors.
A projective motion is induced by a common linear endomorphism,
modulo individual radial velocities. For $\sigma\in\R^r$ with
$\|\sigma\|\le1$, project to
\[
 (x_i,y'_i),\qquad y'_i=(h_i-\sigma\cdot U_i)/D_R.
\]
This preserves selected collinearities by~\eqref{sta:bary}, changing
ordinates and slopes by $o(1)$ uniformly in $\sigma$, since $U_i$
is bounded and $D_R\to\infty$. Differentiating the determinant
shows that $(F_i,G_i)$ is a motion precisely when $G_i-b'F_i$
satisfies~\eqref{sta:bary} on each triple of slope $b'$.

\begin{proposition}\label{sta:planar}
Almost surely, on every sufficiently large retained window and
simultaneously for $\|\sigma\|\le1$, all such motions are
evaluations at $(U_i,y'_i)$ of
\[
 G(U,y)=\sum_{j=0}^{d_0}A_j(U)y^j,\qquad
 F(U,y)=\sum_{j=1}^{d_0}\bigl(jxA_j(U)-B_j(U)\bigr)y^{j-1},
\]
where $d_0=4r-2$ and $A_j,B_j$ are linear forms, satisfying
\begin{equation}\label{sta:field}
 G(U,a+bx)-bF(U,a+bx)=C(a,b)\cdot U
\end{equation}
on $\operatorname{supp}\mu$ for a polynomial $C$ of degree at
most $d_0$. The same assertion holds in the unscaled heights
$h_i-\sigma\cdot U_i$.
\end{proposition}
\begin{proof}
Fields satisfying~\eqref{sta:field} give motions, since their normal
components are scalar lifts. If other motions existed on arbitrarily
large windows, subtract their best uniform polynomial approximations
and normalise. The residual motions have norm and distance from the
polynomial subspace both one. Allow $\sigma$ to vary; the coordinate
and slope shifts remain uniformly $o(1)$. Use velocities as extra
marks in Lemma~\ref{recenter}, mark other labels omitted, and take
a vague empirical limit.

Let $\mathcal O$ be the open convex set of $(a,b)$ for which
$y=a+bx$ lies strictly within the window over all three intervals.
Only $o(R)$ interior labels were omitted, so Fubini and
Lemma~\ref{recenter} exclude omissions on compact rectangles in
$\mathcal O$. Local slopes tend to $b$ by~\eqref{sta:chart}; hence
$G_i-bF_i$ is a bounded lift on the whole limiting graph, and uniquely
\[
 G_i-bF_i=c\cdot U_i.
\]
Evaluation on a spanning list makes $c$ measurable; uniqueness on
the whole graph makes it translation invariant.

Fix almost every $(a,b)$ and write $u=G-bF$. Conditional also on
$c$, Lemma~\ref{recenter} preserves the original law, whose pairs
carry $c\cdot U,c\cdot U'$. Average over $c$ and compare with
that lemma's product formula. Cancelling $(x'-x)/\lambda$ and
symmetrising gives, for $\mu^{\otimes2}$-almost every pair with
$x\ne x'$, 
\[
 \operatorname{Law}(c\cdot U,c\cdot U')
 =\operatorname{Law}_{\Lambda_{U,a+bx}}(u)
  \otimes\operatorname{Law}_{\Lambda_{U',a+bx'}}(u').
\]
Thus $|c\cdot U|\le1+|b|$ almost surely for $\mu$-almost every
$U$. Evaluating at a basis bounds $c$. Its covariance matrix
$\Sigma$ satisfies
\[
 U^\top\Sigma U'=0
\]
for $\mu_*^{\otimes2}$-almost every pair, by independence and
the nullity of equal abscissas. Continuity and spanning give
$\Sigma=0$, so $c=C(a,b)$ is deterministic. Diffuse partners give
\eqref{sta:field} also at abscissa atoms. The coefficients agree
on overlapping rectangles and are measurable and locally bounded
by inversion of the Gram matrix of $U$.

We next show that $C$ is polynomial. Take conditional means of
$F,G$ under $\Lambda_{U,a+bx}$. For almost every fixed $(U,y)$,
\[
 C(y-bx,b)\cdot U=\overline G(U,y)-b\overline F(U,y)
\]
is affine in $b$. In distributional form, on $\mathcal O$,
\[
 (x\partial_a-\partial_b)^2(C\cdot U)=0.
\]
Choose two bases from this full $\mu_*$-measure set with all $2r$
abscissas distinct. For each basis, the product of its $r$ commuting
second-order operators kills $C$, since one factor kills each scalar
product with a basis vector. The two degree-$2r$ symbols are coprime.
Their degree-$2r-1$ multiples span all degree-$4r-1$ forms: both
spaces have dimension $2r$, and a common multiple would have degree
at least $4r$. Thus all derivatives of $C$ of order $4r-1$ vanish.
Smoothing on interior balls and connectedness of $\mathcal O$ make
$C$ polynomial of degree at most $d_0=4r-2$.

For almost every $(U,y)$ with $|y|<1-\eta$, Fubini gives
\[
 G-bF=C(y-bx,b)\cdot U
\]
for almost every velocity mark and almost every sufficiently small $b$. Comparing
constant and linear terms gives the stated formulas, with $A_j,B_j$
the coefficients of $a^j,a^{j-1}b$ in $C(a,b)\cdot U$.
Polynomial continuation extends~\eqref{sta:field} to the support.

Finally subtract this polynomial field. Empirical convergence and
$y'_i=y_i+o(1)$ give residual norm at most $\varepsilon$ at all but
$o(R)$ central labels. Each outer boundary label has $\gg R$ triples
in two separated slope intervals with both partners central, by
Lemma~\ref{sta:windows}. Pair uniqueness excludes bad partners from
all but $o(R)$ of these triples. A good triple in each interval
bounds $G_i-b'F_i$ by $O(\varepsilon)$ at two separated slopes,
hence bounds both velocity coordinates.

Boundary labels are now controlled. Repeat for every remaining
label, avoiding the $o(R)$ bad central labels by pair uniqueness.
Every residual is uniformly $O(\varepsilon)$, contradicting distance
one from the polynomial subspace as $\varepsilon\to0$. Rescaling
ordinates and vertical velocities gives the unscaled assertion.
\end{proof}

\subsection{Rigidity in the full space}
Write $u\odot v=uv^\top+vu^\top$.

\begin{lemma}\label{sta:tensor}
If $V$ is polynomial and $U\odot V(U)$ is linear in $U$ on
$\operatorname{supp}\mu$, then $V$ is constant there.
\end{lemma}
\begin{proof}
We first show that $V$ takes only finitely many values. Choose supported vectors
$e_1,\ldots,e_r$ as a basis, expressing both factors of the tensor
in this basis. By linearity,
\[
 U\odot V(U)=\sum_j U_j e_j\odot V(e_j).
\]
If $U_i\ne0$, the $ii$ entry gives $V_i(U)=V_i(e_i)$.
If $U_i=0$, choose $j$ with $U_j\ne0$. The $ij$ entry then gives
$V_i(U)=V_i(e_j)$. Each coordinate has at most $r$ choices.

Consider a selected triple $u,w,z=\alpha u+\beta w$ with
$\alpha\beta\ne0$. We have
\[
 \alpha u\odot(V(u)-V(z))+\beta w\odot(V(w)-V(z))=0 .
\]
Comparing entries in a basis beginning with $u,w$ gives
\[
 V(u)-V(z)=c\beta w,\quad V(w)-V(z)=-c\alpha u,\quad
 V(u)-V(w)=cz .
\]
If $c\ne0$, each of the three directions belongs to a fixed
finite set of differences of values of $V$. The original first coordinate is one, so there are then only
finitely many possible abscissas. By (iii), these triples have
zero intensity. Thus $V$ is almost surely constant on every edge. Connectedness
makes it constant on all labels, and continuity together with
\eqref{sta:empirical} extends the conclusion to the support. The conclusion is an identity on the
fixed support of $\mu$ for every polynomial satisfying the hypothesis.
\end{proof}

\begin{theorem}\label{sta:rigid}
Almost surely in the connected component, every sufficiently large
retained window in coordinates $(U_i,h_i)$ is infinitesimally
projectively rigid for its selected collinearities.
\end{theorem}
\begin{proof}
Write an infinitesimal motion as $(F_i,G_i)$, choosing radial
representatives so that $F_{i,0}=0$.
Projection to $(x_i,h_i-a\cdot U_i)$ gives planar velocities
$(F_{i,1},G_i-a\cdot F_i)$. Apply Proposition~\ref{sta:planar} at $a=0$ and at the coordinate
vectors. It expresses $G_i,F_i$ as polynomials
$G,F$ in $(U,h)$ of bounded degree. For each $\|a\|\le1$ it gives
\[
 G(U,h)-a\cdot F(U,h)=\sum_{j=0}^{d_0}L_{a,j}(U)(h-a\cdot U)^j
\]
with linear forms $L_{a,j}$. The Gram argument extends this identity
to $\operatorname{supp}\mu\times\R$. Setting $h=a\cdot U$ on a
supported basis determines $L_{a,0}$ polynomially in $a$, so
\begin{equation}\label{sta:all}
 G(U,a\cdot U)-a\cdot F(U,a\cdot U)=C(a)\cdot U
 \qquad(a\in\R^r).
\end{equation}
The Hessian in $a$ is $U\odot V(U)$, where at $h=a\cdot U$,
\[
 V(U)=\tfrac12(G_{hh}-a\cdot F_{hh})U-F_h .
\]
By Lemma~\ref{sta:tensor}, $V(U)=v(a)$ is independent of $U$.
Since the support spans, polarisation gives
\[
 D^2C(a)[z,w]=(z\cdot v(a))w+(w\cdot v(a))z .
\]
For independent $z,w$, evaluate $D^3C(a)[z,z,w]$ in two ways: differentiate
the $(z,z)$ identity in direction $w$, and the $(z,w)$ identity
in direction $z$. Comparing the coefficient of $z$
gives $2z\cdot Dv[w]=w\cdot Dv[z]$. Interchanging $z,w$ forces
both sides to vanish. Thus $v$ is constant and
$C(a)=C(0)+Ba+(a\cdot v)a$.

Finally, vary $a$ in the hyperplane $a\cdot U=t$ in~\eqref{sta:all}.
The resulting identity gives
\[
 (F(U,t),G(U,t))=(-B^\top U-tv,C(0)\cdot U)+\ell(U,t)(U,t)
\]
for some scalar $\ell(U,t)$. This is a common linear motion
modulo radial velocities, as required.
\end{proof}

\subsection{Intrinsic coordinates}\label{sec:intrinsic}
\begin{proposition}\label{sta:allscalar}
On the connected graph the space of all scalar lifts, bounded
or otherwise, is $K\oplus\R h$. On every sufficiently large
retained window its restriction gives the full lift space
isomorphically.
\end{proposition}
\begin{proof}
Write $V_i=(U_i,h_i)$ and let $e$ be the last coordinate vector.
A scalar lift $w$ gives a vertical infinitesimal motion. On a
sufficiently large retained window, Theorem~\ref{sta:rigid} gives
\[
 w_i e=A V_i+t_iV_i
\]
for one endomorphism $A$. Apply a triple relation to both sides. The terms involving $A$
cancel, so the same relation holds among the $t_iV_i$. Uniqueness
of that relation forces the three values $t_i$ to agree. Every large window contains a fixed spanning
list and paths joining it, by the Gram argument and connectedness.
For their common value $t$, the image of $A+tI$ is therefore
vertical. As $U_i\ne0$, every remaining $t_i$ equals $t$ too.
Thus $w$ is a linear form on $V_i$. Its coefficients are fixed by
the spanning list, which is eventually retained with any given
label. Finally $h$ is unbounded by~\eqref{sta:empirical}.
\end{proof}

It follows that $V_i=(U_i,h_i)$ is intrinsic up to one common
linear transformation. In particular ranks and projective
rigidity on finite lists are measurable stationary data.
Indeed a relation on a finite list holds for every scalar lift
exactly when it belongs to the algebraic row span of the triple
equations, by extending a linear functional on the quotient
of the free vector space on labels. Relations on that list
form an increasing union of spaces obtained by finite elimination.
These spaces stabilise by finite dimensionality and determine
the vectors up to change of basis.

\section{A common number field and a finite set of primes}\label{sec:glue}

We seek one number field and one finite set of primes valid in
arbitrarily large windows.

Use the intrinsic coordinates $V_i=(U_i,h_i)$ of
Proposition~\ref{sta:allscalar}. Call a finite subsystem \emph{rigid}
if it spans the full space, every infinitesimal motion is projective,
and every endomorphism preserving its point spans $\R V_i$ is scalar.
Ranks and rigidity are measurable stationary marks. Almost surely
all sufficiently large retained windows are rigid: Theorem~\ref{sta:rigid}
handles motions, and the windows eventually contain a fixed spanning
set and paths joining it. An endomorphism preserving the point spans
has equal eigenvalues along each triple, hence on that spanning set.

\begin{lemma}\label{finitecharts}
Up to projectivity there are finitely many rigid systems of bounded
size, each with algebraic normalised coordinates.
\end{lemma}
\begin{proof}
Send a labelled basis to the coordinate points. Join two coordinate
indices if some vector has both entries nonzero. This graph is
connected; otherwise a nonscalar diagonal matrix, constant on each
component, preserves every point span. Choose a spanning tree and,
for each edge, a vector with both entries nonzero. Diagonal scaling
makes these entries equal. Set one nonzero entry per vector to one.

There are finitely many choices of labels, incidences, basis, tree,
and normalising entries. For each choice, the normalisations and
collinearity minors are polynomial equations over $\mathbb Q$ with
injective differential at every rigid solution. Indeed, a kernel
vector is a projective motion modulo radial velocities. The basis
makes its matrix diagonal, the tree makes it scalar, and the vector
normalisations make the motion zero.

Choose a square subsystem with nonsingular Jacobian and adjoin the
inverse of its determinant. Every complex solution is isolated, so
the augmented system has finitely many solutions, all algebraic.
Take the union over the finitely many choices.
\end{proof}

\subsection{Types}
Decompose $\mu$ into countably many positive measures $\mu_E$
supported on subspaces $E$, each charging no proper subspace of $E$.
Remove positive subspaces in increasing dimension. At each dimension,
distinct ones meet in a null set for the remaining measure, so there
are only countably many. Mark each label by its type $E$. The discarded
null sets contain no label almost surely, by Lemma~\ref{sta:emp}, since
every label occurs in a triple. Testing $x=cU_0$ shows that each type
has constant or diffuse abscissa.

Put $\widehat E=E\oplus\R$, including height. Uniformly over proper
linear subspaces,
\begin{equation}\label{glue:nonconcentration}
 \sup_{H\subsetneq\widehat E}
 \#\{i:U_i\text{ has type }E, |h_i|\le TD_R, V_i\in H\}
 =o_T(R).
\end{equation}
Indeed, Lemma~\ref{sta:emp} with the type indicator gives the
rescaled measure $\mu_E\,dy$. This charges no hyperplane, by the
definition of $\mu_E$ for vertical hyperplanes and by Fubini otherwise.
Any failure gives convergent hyperplanes after rescaling height;
closed neighbourhoods of the limit would then have positive limiting
mass, a contradiction.

\begin{lemma}\label{types}
For three types of positive joint selected intensity, either one has
diffuse abscissas and contains the other two spaces, or their family
$F'_R$ of triples in the rank square of radius $R$ satisfies
$b(F'_R)\gg R^2$ for all sufficiently large dyadic $R$.
\end{lemma}
\begin{proof}
Every two spaces span the sum of all three. The remaining vertex
lies in their sum, and its intensity marginal is nonzero and
absolutely continuous with respect to its type measure, by
Lemma~\ref{sta:emp}. Since that measure charges no proper subspace,
the whole third space lies in the sum. A space equal to this sum
has diffuse abscissa, since it contains all three separated parts.

Otherwise the spaces $E_1,E_2,E_3$ are pairwise incomparable. Every
lifted selected line contains finitely many labels: its projection
to $(x,h)$ has bounded height over $[0,1]$, so the chart bound applies.
Restrict to lines with at most $B$ labels, for a fixed $B$ retaining
positive intensity. Ergodicity and the chart give $\gg R^2$ triples
on $O(R)$ labels. Choose one label independently and uniformly at
each coincident projective point. Each triple survives with probability
at least $B^{-3}$. Fix a good choice and retain one triple per lifted
line, losing at most another factor $B^3$.

Choose generic linear forms $f,g$ on $U$ vanishing on $E_1,E_2$,
respectively, and on no label of either other type; incomparability
and the type null sets permit this. Keep one sign of $f/g$ on the
third type, losing at most half the triples, and make it positive.
Project by
\[
 V\longmapsto
 \left(\frac{f(U)}{f(U)+g(U)},\frac{\ell(V)}{f(U)+g(U)}\right),
\]
where a generic $\ell$ separates the points. The outer parts have
abscissas $0,1$, and the third lies between them. A third point
$(u,v)$ prescribes the decreasing affine map
\[
 p\longmapsto\frac{v-(1-u)p}{u}
\]
between the outer ordinates. All three labellings are injective,
so Lemma~\ref{maps} gives the required bound.
\end{proof}

\subsection{Two-colourings}
Fix a containing type $E$ from Lemma~\ref{types}, and put
$m=\dim\widehat E$. A projective frame consists of $m+1$ points
any $m$ of which are independent. A set without a frame lies in
at most $m$ proper subspaces: if it spans, choose a basis; any
point outside its coordinate hyperplanes completes a frame.

A red--blue colouring of type $E$ is \emph{admissible at $M$} if
no rigid subsystem of at most $M$ labels contains a frame of each
colour. The colouring need not be stationary.

\begin{lemma}\label{colormono}
Almost surely, for every $\varepsilon>0$ there are $M_0,R_0$ such
that, whenever $M\ge M_0$ and dyadic $R\ge R_0$, the minority
colour among the type-$E$ labels in $|h|\le D_R$ has proportion
at most $\varepsilon$, for every colouring admissible at $M$.
\end{lemma}
\begin{proof}
Otherwise choose $M_j,R_j\to\infty$ and admissible colourings with
both proportions bounded below in $|h|\le D_{R_j}$. Pass to an
empirical limit of $(U,h/D_{R_j},\text{colour})$, retaining the
stationary type indicator. On type $E$ the colour measures sum to
$\mu_E\,dy$, and both have positive mass in $|y|\le1$.

Apply Lemma~\ref{recenter} on a compact parameter rectangle of
positive area. No finite rigid subsystem in the local limit contains
a frame of each colour. Such a subsystem would lie in a bounded
box and, since ranks and rigidity are discrete marks, persist once
$M_j$ exceeded its size.

Condition on the line parameters and then on ergodic components;
the underlying law is unchanged. If both colours had positive mass
in Lemma~\ref{sta:emp} on a component, each would have $\gg l$
labels in $|h|\le D_l/2$ for all large dyadic $l$. The retained
rigid window omits $o(l)$ labels, so~\eqref{glue:nonconcentration}
leaves a frame of each colour, a contradiction. Hence the
bichromatic pair intensity is zero on almost every component.

Average over components and integrate the pair formula of
Lemma~\ref{recenter} over the rectangle. Since
\[
 dy\,dy'=|x'-x|\,da\,db,
\]
the product of the original colour measures vanishes on pairs
of distinct abscissas whose line parameters lie there. A countable
cover gives the assertion for all distinct abscissas, keeping the
same empirical limit. Equal abscissas have product measure zero
by diffuseness. This contradicts the two positive colour masses.
\end{proof}

We first use the joint limit to define a majority independently
of the height origin. Count ordered pairs $(i,j)$ at $z_{ij}$,
with $i$ of type $E$ and $j$ in another abscissa interval. Call a
colour the \emph{majority} if its lower limiting proportion among
these first endpoints in $[-R,R]^2$ exceeds $1/2$, along dyadic $R$.
By Lemma~\ref{sta:emp} and spatial averaging, the pair count is
asymptotic to $cR^2$ for some $c>0$. Translating the square changes
$o(R^2)$ pairs, by comparison with concentric squares of radii
$(1\pm\epsilon)R$. Thus the definition is translation invariant.

Put
\[
 N_R=\#\{i:U_i\text{ has type }E, |h_i|\le D_R\}
 \sim 2\mu_E(E)R.
\]
The chart bounds and $D_{2R}/D_R\to2$ put both endpoints of counted
pairs in $|h|\le D_{CR}$ for fixed dyadic $C$. Choose $L,B$ so
that $N_{CR}\le LR$ and each first endpoint contributes at most
$BR$ pairs for all large $R$. Fix
\[
 0<\varepsilon<\min\{1/10,c/(8LB)\}.
\]
Lemma~\ref{colormono} gives common thresholds for $M,R$. At any
fixed $M$ beyond this threshold, the larger colour cannot change
on doubling $R$: the strips are nested and $N_{2R}/N_R\to2$, whereas
$(1-\varepsilon)N_R>\varepsilon N_{2R}$. The other colour therefore
contributes at most $\varepsilon LBR^2$ pairs. Since the total is
at least $cR^2/2$, the larger colour has proportion at least $3/4$.
Every admissible colouring at such an $M$ thus has a unique majority.

For each $M$, retain the triples of the given three types whose
lifted lines contain at most $M$ labels and which lie in a rigid
subsystem of at most $M$ labels with this property: every majority
colour of every colouring admissible at $M$ has a frame of type
$E$ in the subsystem. This selection is stationary and measurable.
Indeed, failure for a subsystem means that for some rational
$q>1/2$ and some $R_0$ there is an admissible colouring with no
frame of one colour there, but pair proportion at least $q$ for
that colour at every dyadic $R\ge R_0$. These are closed conditions
on the compact space of colourings; a solution exists exactly when
every finite collection is satisfiable. Line occupancy is measurable
by counting labels of rank two with the endpoints.

The selections increase with $M$, since admissibility becomes more
restrictive, and exhaust the triples. For the latter assertion, fix
a triple and take retained windows $W_R$ containing it. Choose $M_R$
at least $R$, $|W_R|$, and its lifted line's occupancy. Of the
$\gg R$ labels of type $E$ in $W_R$, all but $o(R)$ have the
majority colour, uniformly over admissible colourings, by the joint
limit in Lemma~\ref{colormono}. Nonconcentration gives a frame.
Thus the selection has positive intensity for all sufficiently
large $M$. On the event of spatial convergence for all integer $M$,
fix one $M$ large enough for positive intensity and the majority
bound. Keep this $M$ fixed henceforth.

\subsection{Reduction modulo primes}
Normalise all rigid subsystems of at most $M$ labels containing a
frame of type $E$, as in Lemma~\ref{finitecharts}, and use a basis
of type $E$ for coordinates on $\widehat E$. Their vectors in
$\widehat E$ give finitely many algebraic arrays. Let $K\subset\R$
be the number field generated by their entries. Choose a finite set
$S$ of primes outside which all nonzero minors and all coefficient
ratios in triple relations are units. The vectors are then locally
primitive, and reduction preserves ranks.

For each retained triple fix a subsystem with the majority property
before choosing a colouring. The constant colouring gives a frame
of type $E$ in each. Use one as reference coordinates on $\widehat E$.
We claim that all chosen transitions to the reference system are
defined over $K$ and invertible up to scale outside $S$.

Fix $\mathfrak p\notin S$ and a proper residue subspace $H$.
Colour a type-$E$ label blue if its reference point is defined over
$K$ and its primitive reduction lies outside $H$, and red otherwise.
This colouring is admissible. Indeed, a blue frame in a rigid
subsystem of size at most $M$ determines its transition on
$\widehat E$ over $K$. In the bases given by its first $m$ points,
the transition is diagonal, with entries proportional to $w_j/u_j$
if its last point has coordinates $(u_j),(w_j)$. Every point of the
subsystem in $\widehat E$, including the red points, is therefore
defined over $K$ in the reference coordinates.

Scale this transition to be integral at $\mathfrak p$ with nonzero
reduction $T$. A red frame would have local reductions spanning
the residue space and mapping into $H$: a nonzero image represents
the reference reduction, and a zero image also lies in $H$. Hence
$\operatorname{im}T\subset H$. The blue frame must then reduce into
$\ker T$, since its reference reductions lie outside $H$. Its local
reductions span, contradicting $T\ne0$.

The reference subsystem has no red frame, since all its points are
defined over $K$ and reduction preserves ranks. Its majority property
therefore makes blue the majority, so every chosen subsystem contains
a blue frame. Taking $H=\{0\}$ at one prime shows that all chosen
transitions are defined over $K$. At every prime outside $S$ their
reductions are now determined up to nonzero residue scalars. If one
reduction $T$ were singular, take $H=\operatorname{im}T$. Its blue
frame would reduce into $\ker T$, again impossible. This proves the claim.

All vertices of retained triples lie in $\widehat E$. In a finite
square choose $K$-representatives $v_i$ and relations
\[
 \sum_{i\in e}a_{e,i}v_i=0.
\]
Fix $\mathfrak p\notin S$ and put
$w_i=\min_j\operatorname{ord}_{\mathfrak p}(v_{i,j})$.
On an edge write $v_i=\lambda_i B u_i$, where the $u_i$ are local
primitive vectors and $B$ is locally invertible. Then
$w_i=\operatorname{ord}_{\mathfrak p}(\lambda_i)$. The relation on
$u_i$ is unique up to scale and has unit coefficient ratios. Hence
\begin{equation}\label{glue:valuations}
 \operatorname{ord}_{\mathfrak p}(a_{e,i})+w_i
 \quad\text{is independent of }i\in e.
\end{equation}

Join vertices on a common triple and root a spanning tree in each
component. For a child $j$ of $i$ on an edge $e$, rescale $v_j$ by
$a_{e,j}/a_{e,i}$ using the current coefficients. The two coefficients
now agree, so by~\eqref{glue:valuations} their $w$-values agree at
every prime outside $S$. Proceeding along the tree makes $w$
constant on each component simultaneously at these primes. Thus all
coefficient ratios are $S$-units. Divide each relation by one
coefficient; the resulting $K,S$ are independent of the square.

\begin{proof}[Proof of Theorem~\ref{target}]
Assume~\eqref{failure}. On an ergodic component of positive selected
intensity, perform the thinning of Section~\ref{sec:thin} and the
component and basis choices of Section~\ref{sec:lifts}. Choose three
types of positive joint intensity. Lemma~\ref{types} gives
$b(F_R)\gg R^2$ for all large dyadic $R$ unless one type contains
the others.

In that case the preceding argument gives $S$-unit relations on
$\gg R^2$ triples with $O(R)$ vertices, over fixed $K,S$. Select
distinct lifted points and lines as in Lemma~\ref{types}, losing a
factor depending only on $M$. Theorem~\ref{units} and monotonicity
again give $b(F_R)\gg R^2$.

Thus $\liminf_R b(F_R)/R^2>0$ almost surely on these components,
whereas Lemma~\ref{rare} gives a dyadic subsequence along which the
ratio tends to zero almost surely. The contradiction proves the
theorem, with $F'=F[D]$ for a maximising $D$.
\end{proof}

\section{Few ordinary lines}\label{stab:section}

Let $T$ count the ordinary lines of $P$. We use the following
form of Green and Tao's angular partition.

\begin{lemma}\label{stab:partition}
Let $P$ have $n$ points, at most $k$ on a line, with $n$
sufficiently large in terms of $k$. For each $p\in P$ there is
a partition of $P\setminus\{p\}$ into blocks of two kinds:
\begin{enumerate}
\item A block lies on a line through $p$, and has at most $k-1$ points.
\item A block consists of all partners in a consecutive interval
of directions through $p$. The block and $p$ lie on an irreducible
cubic. Each represented direction contains exactly two partners
$q,r$, and $p,q,r$ are its only points of $P$.
\end{enumerate}
Summed over all anchors, the number of blocks is $O_k(T+n)$.
\end{lemma}
\begin{proof}
Apply Green and Tao~\cite[Lemma~5.2 and its proof]{GT} with
$K=2+T/n$ and $L_0$ the least integer greater than $\max\{10,k\}$.
For $n>4kL_0$, no $4L_0$ concurrent lines cover $P$. Their lemma
gives $O(L_0^3Kn)=O_k(T+n)$ blocks on curves of degree at most
three through the anchors. Each component of a nonlinear curve
contains at least $L_0$ points, excluding line components. The
partner pairs give three collinear points on the curve, excluding
an irreducible conic. Hence the nonlinear curves are irreducible cubics.

In their construction, a nonlinear block consists of the dual lines
meeting a segment of $p^*$. Its vertices give consecutive directions
through $p$, with both partners present. The remaining vertices give
the line blocks, proving the assertion.
\end{proof}

\begin{proof}[Proof of Theorem~\ref{stability}]
Take distinct abscissas and assume $T\le\eta_kn^2$, choosing
$\eta_k$ below. First we find a cubic containing at least $3n/4$
points. Cut the cyclic direction orders in Lemma~\ref{stab:partition}
at the vertical direction. At most one block per anchor splits,
so there remain $O_k(T+n)$ blocks. No partner pair is separated,
and each nonlinear block is consecutive in slope order.

For such a block $S$ with anchor $p$, put $s=|S|$ and use
\[
 h(x,y)=\frac{y-y_p}{x-x_p}
\]
on each side of $x_p$. Choose its slope interval $J$ with ends
between successive directions; these two half-planes with $h\in J$
give exactly $S$. Choose a large absolute integer $a$ and put
$L=10^4(a+2)$, with $a$ large enough for Lemma~\ref{arc-count}.
Lemma~\ref{arc-produce} on both sides of $p$ makes all but
\[
 O(a+1)+\frac{3s(a+2)}L
\]
members of $S$ starts. Their window boundaries pass through $p$,
outside each window's abscissa interval.

Discard line blocks and nonlinear blocks of size less than $2U$,
losing $O_{k,U}(T+n)$ ordered anchor--partner pairs. For $U$ large
enough, at least $0.99s$ members of each remaining block are starts.
For each cubic $C$, let $S_C$ be the union of these starts and put
$R_C=|S_C|$. Every nonempty $S_C$ has $R_C\ge U$.

A block gives $s$ ordered pairs of mates $(q,r)$, at least $0.98s$
of which have both entries in $S_C$. Each pair determines its
anchor uniquely, since its line contains exactly three points
of $P$. Thus there is no repetition across blocks or anchors, and
\begin{equation}\label{stab:paircount}
 \sum_C R_C^2\ge0.98n(n-1)-O_{k,U}(T+n).
\end{equation}

Distinct cubics meet at most nine times, so~\eqref{arc-dyadic},
applied to $P\cap C$, gives
\[
 \sum_{U\le R_C<\lambda n}R_C^2\ll(\lambda+1/U)n^2.
\]
Its constant is absolute, as $a,L$ are fixed. Choose $U$ large
and then $\lambda$ small so this is at most $0.05n^2$. Next choose
$\eta_k$ small and $n$ large. Equation~\eqref{stab:paircount} yields
\begin{equation}\label{stab:largecurves}
 \sum_{R_C\ge\lambda n}R_C^2\ge0.85n^2.
\end{equation}

At most $2/\lambda$ cubics enter this sum. Otherwise, for
$j=\lfloor2/\lambda\rfloor+1$ of them, their union in $P$ has
at least
\[
 j\lambda n-9\binom j2>n
\]
points for large $n$. Their sets $S_C$ meet pairwise at most nine
times, whence
\[
 \sum_{R_C\ge\lambda n}R_C\le n+O_\lambda(1).
\]
If every $R_C<3n/4$, the sum in~\eqref{stab:largecurves} is at
most $(3n/4)(n+O_\lambda(1))$, a contradiction. Some cubic $C_0$
therefore contains at least $3n/4$ points.

Put $w=|P\setminus C_0|$ and return to the full partitions.
Count the $(n-w)w$ ordered pairs $(p,q)$ with $p\in C_0$ and
$q\notin C_0$. Line blocks contribute $O_k(T+n)$. Every other
contributing block lies on a different cubic. If the mate $r$
of $q$ lies on $C_0$, it is one of at most nine intersection
points, giving nine choices per block. Otherwise the ordered
outside pair $(q,r)$ determines $p$. Hence
\[
 (n-w)w\le O_k(T+n)+w(w-1).
\]
Since $w\le n/4$, we obtain $nw/2\ll_k T+n$, and therefore
$w\ll_k1+T/n$.
\end{proof}

\section*{Acknowledgements}
The author used GPT-5.5, GPT-6.1 Sol and GPT-6 Astra as aids in
developing and checking parts of the argument and in revising the
exposition. This assistance included checks of the projection sweep
(Section~\ref{sec:sweep}), conditional laws and projective rigidity
(Section~\ref{sec:rigid}), and the common-field and prime-reduction
argument (Section~\ref{sec:glue}). The models were also used for
literature searches and to locate relevant references. The author
directed the work and is responsible for the mathematical content,
the references, and the final manuscript.

\end{document}